\documentclass{article}
\usepackage{graphicx} 
\usepackage{amsmath,enumerate}
\usepackage{amssymb}
\usepackage{amsthm}
\usepackage{xcolor}
\usepackage{hyperref}
\usepackage[a4paper]{geometry}
\usepackage{soul}

\newtheorem{theorem}{Theorem}[section]
\newtheorem{lemma}[theorem]{Lemma}
\newtheorem{proposition}[theorem]{Proposition} 

\newtheorem{corollary}[theorem]{Corollary}

\newtheorem{definition}[theorem]{Definition}

\newtheorem*{assumption}{Main Assumption}

\newtheorem{mainthm}{Theorem}

\newtheorem{remark}{Remark}[section]

\def\1{\raisebox{2pt}{\rm{$\chi$}}}
\def\a{{\bf a}}

\def\R{\mathbb{R}}

\def\div{\mbox{div}\, }

\title{Long-time invasion for flux-{saturated} reaction-diffusion equations of FKPP type}
\author{Juan Calvo\thanks{Departamento de Matemática Aplicada and Research Unit “Modeling Nature” (MNat), Avda. Fuentenueva s/n, Facultad de Ciencias, Universidad de Granada, 18071 Granada, Spain. E-mail: \texttt{juancalvo@ugr.es}, \texttt{campos@ugr.es}} \and Juan Campos\footnotemark[1] \and Ramon Oliver-Bonafoux\thanks{Dipartimento di Informatica, Università di Verona. Strada le Grazie 15, 37134 Verona, Italy. E-mail: \texttt{ramon.oliverbonafoux@univr.it}}}

\begin{document}

\maketitle

%%%%%%%%%%%%%%%%%%%%%%%

\begin{abstract}
We consider a class of flux-limited reaction-diffusion equations of FKPP type with the real line as spatial domain. In analogy with the classical case of linear diffusion, we establish the existence of an invasion speed which governs the long-time dynamics of the solutions of the equation for a large class of initial data. Such a speed coincides with the minimal speed for which entropy traveling fronts exist. Our approach is based on comparison arguments with suitable sub- and supersolutions, which are enabled by the fact that log-concavity is preserved by the flow.

	

\end{abstract}

\section*{Introduction}
\renewcommand{\theequation}{\arabic{equation}}
\renewcommand{\theremark}{\arabic{remark}}
\setcounter{equation}{0}
This paper is devoted to the study of the long-time behavior of solutions to the \emph{flux-limited reaction-diffusion equation}
\begin{equation}
\label{eq:modelo1}
\tag{FLRD}
\begin{array}{ll}
\displaystyle
u_t = \nu \,  \left(\frac{u\,  u_x}{\sqrt{u^2 + \frac{\nu^2}{c^2}(u_x)^2}} \right)_x + F(u),\hspace{0.3cm} & {\rm in}
\hspace{0.2cm} \R_0^+\times \R,
\end{array}
\end{equation}
where $\nu>0$ is the diffusion parameter, $c>0$ is the characteristic speed and $F$ is a \emph{monostable reaction term} of FKPP type with $F(0)=F(1)=0$ and fulfilling an additional technical property, see the Main Assumption below. In particular, the standard logistic reaction term $F(u)=ru(1-u)$, $r>0$, fits into our framework. A distinctive feature of \eqref{eq:modelo1} arises from its nonlinear diffusion term, which imposes $c$ as an upper bound for the speed of propagation. This is in contrast with the case of linear diffusion (for which the information propagates at infinite speed) as well as with the case of nonlinear diffusion of porous media type (for which the propagation speed is finite, but arbitrarily large). Rosenau \cite{Rosenau1992} introduced \eqref{eq:modelo1} without the reaction term as a model of diffusion equation which respects the speed of sound as the maximal velocity of propagation. Equation \ref{eq:modelo1} (again with $F=0$) is also linked to optimal transport theory, as shown by Brenier \cite{Brenier2003}, who also coined the term \textit{relativistic heat equation} for such a model. Since equation \ref{eq:modelo1} is strongly degenerate, its analysis is far from obvious. The corresponding initial value problem (with or without reaction terms) was extensively studied by Andreu, Caselles and Mazón, see e. g. \cite{Andreu2005parabolic,Andreu2005elliptic,Andreu2010FKPP}. In particular, they showed in \cite{Andreu2010FKPP} that the initial value problem associated to \eqref{eq:modelo1} is well-posed provided that one restricts to a suitable class of \emph{entropy solutions}. Their analysis also shows that such entropy solutions to \eqref{eq:modelo1} might sustain 
discontinuous interfaces (with infinite slope on their derivatives) which persist in time and move at speed $c$, thus providing rigorous ground for the statement that $c$ is the maximal speed of propagation for \eqref{eq:modelo1}. More precisely, following the techniques introduced in \cite{Andreu2006}, it was proven in \cite{Andreu2010FKPP} 
that given an initial datum $0 \leq u_0 \leq 1$ (either integrable or satisfying a technical condition regarding its behavior at infinity), the spatial support of the associated entropy solution $u(t)$ to \eqref{eq:modelo1} satisfies 
\[
 \mbox{supp}\ u(t)\subset  \mbox{supp}\ u_0 \oplus [-ct,ct]
 \]
and equality holds above provided that the initial datum is locally separated from zero, in the sense that
 \begin{equation}
 \label{eq:separated}
 \text{for any compact set}\ C \subset \mbox{int}\, (\mbox{supp}\ u_0), \ \text{there is}\ \alpha_C>0\ \text{such that}\ u_0 \ge \alpha_C\ \text{a.e. in}\ C,
 \end{equation}
which is the case for $u_0$  smooth within the interior of its support. Let us also mention that related models of flux-limited diffusion equations were also considered by Mihalas and Mihalas \cite{MihalasBook}, Bertsch and Dal Passo \cite{BertschDalPasso}, Blanc \cite{Blanc1993}, Chertock, Kurganov and Rosenau \cite{ChertockKurganovRosenau}, {Morel \cite{MOREL2000769}, Olson, Auer and Hall \cite{OLSON2000619}}, as well as in unpublished work by Wilson (see \cite{MihalasBook}). 

In parabolic problems, a traveling wave is a form-invariant solution that travels at constant speed
$\sigma$ thanks to the balance between diffusion and reaction or advection. Mathematically, the traveling wave analysis reduces the reaction-diffusion equation to an ordinary differential equation and, in practice, it serves to analyze the advance of fronts, estimate propagation speeds, and in general study the
asymptotic dynamics of the system.

Reaction-diffusion equations with \textit{linear} diffusion and monostable reaction term $F$, i.e.
\begin{equation}
\label{eq:linear} 
u_t=\nu \, u_{xx}+F(u)
\end{equation}
were studied using traveling wave analysis, independently by Fisher \cite{Fisher1937} and Kolmogorov, Petrovskii and Piskunov \cite{KPP} (FKPP) in the 1930s as models for describing the dynamics of invading populations which, on the one hand, spread within a certain media (which is accounted by \textit{diffusion}) and, on the other hand, grow in size or reproduce (which is modeled by \textit{reaction}).

The works \cite{Fisher1937,KPP} showed the existence of a critical speed parameter
\begin{equation}\label{eq:sigma_FKPP} 
\sigma_{\mathrm{FKPP}}^*:= 2\sqrt{\nu \, F'(0)}>0
\end{equation}
for which \emph{traveling wave solutions} to \eqref{eq:linear} exist %(and are unique)
provided that their speed is not smaller than $\sigma_{\mathrm{FKPP}}^*$. The value given by \eqref{eq:sigma_FKPP} was discovered experimentally in \cite{Luther1906}. However, this contribution does not discuss traveling waves at all; hence \eqref{eq:sigma_FKPP} was not interpreted here as a wavespeed but rather as a propagation speed. The authors in \cite{KPP} shows also that the evolution of an initial condition given by a Heaviside function resembles a traveling wave profile that propagates with the minimum admissible speed. A connection was already beginning to emerge between the  propagation as described in \cite{Luther1906} and the minimum propagation speed of traveling waves. Four decades more elapsed before the aforementioned connection was clarified by Aronson and Weinberger \cite{Aronson1975}, who did show that the minimum speed for traveling wave profiles agrees with the (bulk) propagation speed for solutions with initial data that are compactly supported.

The traveling wave solutions discussed above are also usually called \emph{traveling fronts} to emphasize the fact that they connect equilibrium states of the system and thus adopt a front-like shape. In mathematical terms, a traveling front solution $u(t)$ to \eqref{eq:linear} is thus a solution of the form $u(t,x)=\phi_\sigma(x-\sigma t)$, where $\sigma \in \R$ is the \textit{speed} of the wave and $\phi_\sigma$ is its \textit{profile}, which solves
\[
\nu \phi_\sigma''+\sigma\phi_\sigma'+F(\phi_\sigma)=0 \quad \mbox{ on }\R,
\]
is monotonically decreasing and satisfies 
\begin{equation}\label{eq:conditions_infinity}
\lim_{\xi \to -\infty}\phi_\sigma(\xi)=1 \quad \mbox{ and } \lim_{\xi \to +\infty}\phi_\sigma(\xi)=0.
\end{equation}
The results proven in \cite{Aronson1975} (and previously in \cite{KPP} for the case in which the initial datum is the Heaviside function) show that for a class of initial conditions $u_0$ (including compactly supported functions with large enough support as well as functions close to $1$ at $-\infty$ and decaying sufficiently fast to $0$ at $+\infty$) the associated solution $u(t)$ to \eqref{eq:linear} satisfies
\[
    \lim_{t \to +\infty}u(t,x+\sigma t) = \begin{cases}
1 &\mbox{ if } 0<\sigma < \sigma_{\mathrm{FKPP}}^* \\
0 &\mbox{ if } \sigma> \sigma_{\mathrm{FKPP}}^*
    \end{cases}
\]
uniformly on compact sets. In fact, it was proved by Uchiyama \cite{Uchiyama} and more generally by Bramson \cite{Bramson} (see also Lau \cite{Lau1985} for a different approach) that more can be said: The critical front $\phi_{\sigma_{\mathrm{FKPP}}^*}$ is a global attractor of \eqref{eq:linear} (for a suitable class of initial data) after the change of spatial variables $\xi=x-m(t)$, with $m(t)$ behaving (in some sense) as $\sigma^*_{\mathrm{FKPP}}t$ for large $t$. The approaches taken in \cite{Aronson1975,Uchiyama,Lau1985} rely on the fact that \eqref{eq:linear} satisfies a comparison principle.

Since equation \eqref{eq:modelo1} is also a reaction-diffusion model (despite diffusion being nonlinear instead of linear), it seems natural to aim at extending the previous results from \eqref{eq:linear} to \eqref{eq:modelo1} in order to provide a more realistic depiction in which the invading population is assumed to spread within the underlying medium at the finite speed $c$. In this direction, in \cite{Campos2013} it was proved that there exists a critical speed parameter $\sigma^*$ not larger than $c$ such that non-increasing traveling wave solutions to \eqref{eq:modelo1} satisfying the conditions at infinity \eqref{eq:conditions_infinity} exist if and only if their speed is not smaller than $\sigma^*$, analogously to what is observed in the linear case. However, important differences between the two situations arise. When the minimal speed $\sigma^*$ is equal to $c$, the wave profile for $\sigma=\sigma^*$ has a number of salient features: it is  smooth, decreasing and separated from zero on $(-\infty,\xi_0)$ (for a certain $\xi_0 \in \R$), whereas it is equal to zero on $(\xi_0,+\infty)$. Such a profile $\mathfrak{u}_{c}$ is thus discontinuous (see Figure \ref{Fig:wave_profiles} below) and solves (for $\sigma=c$) its associated differential equation
\begin{equation}
\label{eq:profile_intro}
\tag{TW$_\sigma$}
\nu \left(\frac{\mathfrak{u}_\sigma \mathfrak{u}_\sigma'}{\sqrt{\mathfrak{u}_\sigma^2 + \frac{\nu^2}{c^2}(\mathfrak{u}_\sigma')^2}} \right)' + \sigma \mathfrak{u}_\sigma' + F(\mathfrak{u}_\sigma) = 0 
\end{equation}
in the weak sense of \emph{entropy solutions}, which amounts to a vertical contact angle on the discontinuity point $\xi_0$. In all other situations (that is, if $\sigma^*=c$ and $\sigma>\sigma^*$ or if { $\sigma^*<c$} and $\sigma\geq\sigma^*$) there exists a monotonically decreasing  { classical smooth solution $\mathfrak{u}_{\sigma}$} to \eqref{eq:profile_intro} which connects $1$ and $0$ (see again Figure \ref{Fig:wave_profiles} below). The equality $\sigma^*=c$ is equivalent to 
\begin{equation*}
\frac{c^2}{\nu F'(0)}\le \left(\frac{1+\sqrt{5}}{2}\right)^{5/2}\:
\end{equation*}
and, more generally, $\sigma^*$ can be computed according to \cite[(26)]{Campos2013}. In any case, the value of $\sigma^*$ depends only on $F'(0)$ and the parameters $c$ and $\nu$, analogously to the so-called \emph{pulled} case for \eqref{eq:linear}. In this paper, we show, in the spirit of \cite{Aronson1975}, that $\sigma^*$ is the invasion speed of \eqref{eq:modelo1}. To our knowledge, ours is the first contribution of this sort dealing with reaction-diffusion flux-limited models such as \eqref{eq:modelo1}. Let us now give a precise formulation of our main results. We assume that the reaction term satisfies the following properties:
\begin{assumption}
The function $F: \R \rightarrow \R_0^+$ can be written as $F(u)=u\, K(u)$, where $K:[0,1]\rightarrow \R_0^+$ verifies the following: 
\begin{enumerate}[$(i)$]
 \item  $K\in C^1([0,1])$ with $K(1)=0$.
 \item  $K'(u)<0$ for $u\in ]0,1]$.
 \item\label{asu_technical}  $K'(u)u$ is decreasing for $u\in ]0,1[$.
\end{enumerate}

\end{assumption}
The former hypotheses are rather standard. They imply that $F$ is a monostable reaction term of FKPP type; we actually have that $F$ is Lipschitz and such that $F(0)=F(1)=0$, $\kappa:=K(0)=F'(0)>0$ and $F'(1)<0$. In the case of linear diffusion, the Main Assumption ensures that pulled invasion takes place (see Hadeler and Rothe \cite{HadelerRothe}) and, moreover, that stabilization effects due to diffusion (related to the so-called Allee effect) do not take place. 
Condition \ref{asu_technical} on $K$ is helpful to cope with specific features of the tempered diffusion considered here, see Lemma \ref{lemma:logconcave} and Theorem \ref{th:ACM_log-concavity} below. Moreover, it has a neat  interpretation in the context of ecological modeling. In the specific case of the logistic model, the loss term is quadratic, which entails the fact that the individuals of the population die due to binary encounters. In a more general situation, we can keep this interpretation for the loss term, if we regard the death rate as population-dependent. 

 The Main Assumption is verified in the Fisher case $F(u)=ru(1-u)$ for $r>0$. Additional cases of interest covered by our framework are: (i) $K(u)=\alpha (1-u^p)$ with $p>1$, (ii) $K(u)=(\beta u+\alpha )(1-u)$, with $0\leq \beta<\alpha$.

We will focus on entropy solutions of \eqref{eq:modelo1} as considered in \cite{Andreu2005parabolic,Andreu2010FKPP}. For the convenience of the reader, a detailed account is given in Section \ref{sect:prel} 
below, see in particular Definition \ref{def:espb}. Given a (measurable) bounded nonnegative function $u_0$, an entropy solution to \eqref{eq:modelo1} with initial condition $u_0$ always exists (see \cite[Proposition 3.14]{Andreu2010FKPP}). Uniqueness holds provided that either $u_0 \in L^1(\R)$ or, more generally, that the condition of \emph{null flux at infinity} (see Definition \ref{def:null_flux} below) is also imposed to entropy solutions.
\begin{remark}
Notice that entropy solutions to \eqref{eq:modelo1} with initial datum in $L^1\cap L^\infty$ have null flux at infinity indeed -thanks to the inequality 
\[
\left| 
\frac{\nu \,u\,  u_x}{\sqrt{u^2 + \frac{\nu^2}{c^2}(u_x)^2}}
\right|
\le c |u|.
\] 
This need not be the case when the initial datum is just bounded. However, there are some classes of bounded initial conditions for which an entropy solution having null flux at infinity can be constructed. One important instance is that of the traveling wave solution to \eqref{eq:modelo1} constructed in \cite{Campos2013}. Another class of initial data for which a null flux entropy solution exists is given by the following conditions:
\begin{enumerate}
   \item\label{cond:nf1} there exists $\alpha$ positive such that $u_0(x) \geq \alpha$ for a.e. {$x \in ]-\infty,0]$} and $u_0(x)=0$ for a.e. $x \in [0,+\infty[$.
   
   \item\label{cond:nf2} 
   $u_0$ is log-concave within the interior of its support.
   
\end{enumerate}

See \cite[Proposition 3.15]{Andreu2010FKPP} for a proof of this claim (actually, the case considered there is that of initial data supported on $]0,+\infty[$, but an inspection of the proof shows that they might as well be supported on $]-\infty,0]$). {It seems reasonable to believe that one should be able to obtain a similar result under hypotheses weaker than Conditions \ref{cond:nf1} and \ref{cond:nf2} above, but we do not investigate such a question here}.
\end{remark}

Another important property satisfied by (null flux) entropy solutions of \eqref{eq:modelo1}, proven in \cite{Andreu2010FKPP}, is a form of \emph{comparison principle}, see Theorems \ref{th:subsuper} and \ref{th:subsuper_bis} below for a precise statement. In particular, given an initial condition such that $0 \leq u_0 \leq 1$ a.e. on $\R$, its associated entropy solution $u(t)$ is such that $0 \leq u(t) \leq 1$ a.e. on $\R$ for a.e. $t \in \R_0^+$.
We are now ready to state our main contributions:
\begin{mainthm}[Main result, case of compactly supported initial conditions]\label{th:main_bump} Let $u_0$ be a compactly supported initial condition {not a.e. equal to $0$} and such that $0\le u_0\le 1$ a.e. on $\R$. Consider $u(t)$ be the entropy solution of \eqref{eq:modelo1} with initial condition $u_0$. Then, 
\[
\lim_{t\to +\infty} \lVert u(t,\cdot+\sigma t)-1 \rVert_{L^\infty([-L,L])} = 0 \quad \mbox{ if } \lvert \sigma \rvert <\sigma^*
\]
and
\[
\lim_{t\to +\infty} \lVert u(t,\cdot+\sigma t) \rVert_{L^\infty([-L,L])} = 0 \quad \mbox{ if } \lvert \sigma \rvert>\sigma^*,
\]
for all $L>0$.
\end{mainthm}
\begin{mainthm}[Main result, wider class of initial conditions]
\label{th:main_front}
Let $u_0$ be an initial condition {not a.e. equal to $0$} such that $0 \leq u_0 \leq 1$ a.e. on $\R$. Assume further that $u_0$ generates a unique null flux entropy solution $u(t)$ of \eqref{eq:modelo1}, such that $u(t)\in BV_{loc}(\R)$ for a.e. $t$ (for instance, conditions \ref{cond:nf1} and \ref{cond:nf2} above hold). Then, for all $L>0$
\[
\lim_{t\to +\infty} \lVert u(t,\cdot+\sigma t)-1 \rVert_{L^\infty([-L,L])} = 0 \quad \mbox{ if }  0<\sigma  <\sigma^*.
\]
For $\sigma>\sigma^*$, assume further that:
\begin{itemize}
    \item If $\sigma^*=c$, then
    $u_0(x)=0$ for a.e.  $x \geq 0.$ 
    
    \item If $\sigma^*<c$, then there exist $C_0>0$ and $\sigma_1 \in ]\sigma^*,\min\{\sigma,c\}[$ such that
\begin{equation}\label{eq:decay_initialdatum}
u_0(x) \leq  C_0\,{e^{-\frac{\kappa}{\sigma_1} x}} \mbox{ for a.e. }x \in \mathbb{R}.
\end{equation}
\end{itemize}
Then,
\[
\lim_{t\to +\infty} \lVert u(t,\cdot+\sigma t) \rVert_{L^\infty([-L,L])} = 0
\]
for all $L>0$.
\end{mainthm}
Theorem \ref{th:main_bump} addresses the situation of compactly supported initial conditions. In such a case, invasion occurs from the center to both the left and to the right {ends of the real line. Theorem \ref{th:main_front} considers a wider class of initial conditions (for instance, ``front"-type initial conditions), and thus invasion is only guaranteed to occur towards the right end of the real line}. The proofs of Theorems \ref{th:main_bump} and  \ref{th:main_front} are contained in those of Theorems \ref{th:lower_comparison} and \ref{th:upper_comparison_extra} below.

The study of traveling waves in reaction-diffusion models has been usually tied to the understanding of the evolution of compactly supported initial configurations. Recall that \cite{Aronson1975} showed that for equation \eqref{eq:linear} the minimum speed of wave profiles coincides with the propagation speed of solutions that initially have compact support —this is analogous to the value described in Theorem \ref{th:main_bump}, but in the context of natural diffusion. The study of traveling waves is generally a simpler problem; in fact, there are numerous papers where the connection to propagation speed is not established —often, this is explored in a separate, subsequent paper, and sometimes a significant amount of time may elapse between the two studies. 

Studies similar to the one we carry out in this paper have also been conducted in other (monostable) settings with nonlinear diffusions, mostly of porous media type. We highlight the works by de Pablo and S\'anchez \cite{dePabloSanchez1998} 
 and subsequently that of G\'arriz \cite{Garriz2020}, who 
 study this propagation phenomena for the porous medium operator. 
 Similarly, two papers by Audrito and V\'azquez \cite{AudritoVazquez2017,AudritoVazquez2020}, addressed this ``minimum speed/propagation speed'' problem for what they term a ``doubly degenerate'' operator. Without any claim of exhaustiveness, we also find worth mentioning the works of Aronson \cite{Aronson1979}, Newman \cite{Newman1983}, de Pablo and V\'azquez \cite{dePabloVazquez1991}, Biró \cite{Biro2002}, Medvedev, Ono and Holmes \cite{Medvedev2003}, Kamin and Rosenau \cite{KaminRosenau2004}, Du, G\'arriz and Quir\'os \cite{Du2025} and the references therein. Note however that, although our work is conceptually similar to the former studies, our setting is quite different, as the tempered diffusion term appearing in \eqref{eq:modelo1} allows for entropy solutions with jump discontinuities, which is precluded by diffusion terms of porous media type.

As mentioned, equation \eqref{eq:modelo1} obeys a comparison principle. Thus, it seems natural to aim at proving Theorems \ref{th:main_bump} and \ref{th:main_front} by adapting the strategy implemented in \cite{Aronson1975}. That is the approach taken here. As a first step, we perform (using ideas and tools from \cite{Campos2013}) an analysis of the planar diagram associated to \eqref{eq:profile_intro} which yields the existence of appropriate subsolutions to \eqref{eq:modelo1} on frames traveling at speed $\sigma$ slower than $\sigma^*$, see Lemma \ref{lm:st_sbsl} below. The next step is to show that the subsolutions converge to $1$ as $t \to +\infty$ uniformly on compact sets, which we do in Proposition \ref{pr:fundamental_comparison}. At this point we meet an important difficulty, as the strongly degenerate character of \eqref{eq:modelo1} implies that, even if the solution is uniformly separated from zero (a fact that holds by the comparison principle), there is not a clear way to obtain uniform-in-time estimates for $u_x(t)$ (indeed, equation \eqref{eq:modelo1} becomes degenerate as $u_x(t,x)$ approaches $+\infty$ or $u(t,x)$ approaches $0$) to be used to pass to the limit $t \to +\infty$. This is in contrast with the porous media case, where uniform gradient estimates can be obtained from parabolic regularity results as long as the solution is separated from zero (see e. g. \cite[Theorem 2.4]{Medvedev2003}). We circumvent this obstacle by exploiting the fact that \eqref{eq:modelo1} preserves the \emph{log-concavity} of solutions (within the interior of their support) as long as the reaction term meets certain requirements. This was proven in \cite{Andreu2008,Andreu2010FKPP} for the Fisher case $F(u)=ru(1-u)$, based on work by Giga et. al. \cite{Giga}. Here we observe (see Theorem \ref{th:ACM_log-concavity} below) that such a result can be extended to the more general class of reaction terms which satisfy condition \ref{asu_technical} in the Main Assumption. We then show that log-concavity of the solutions yields uniform-in-time gradient estimates (see Lemma \ref{lm:Lipschitz_estimates} below) that allow us to apply parabolic regularity results and perform the passage to the limit $t \to +\infty$ in order to complete the proof of the first part of the statements of Theorems \ref{th:main_bump} and \ref{th:main_front} (given in Theorem \ref{th:lower_comparison}), as our subsolutions are log-concave inside their supports. The proof of the other statements in Theorems \ref{th:main_bump} and \ref{th:main_front} is rather different. When $\sigma^*=c$ and $u_0$ vanishes near $+\infty$, it is simply a consequence of the fact that the supports of the solutions move at speed not larger than $c$ (a consequence of the fact that the Heaviside function is a supersolution for \eqref{eq:modelo1} when written in the frame traveling at speed $c$). For the case in which $\sigma^*<c$ or $u_0$ does not vanish near $+\infty$, we construct front-type supersolutions for $\sigma \in ]\sigma^*,c[$ (see Lemma \ref{lm:neu_supersols} below) and we use them to provide a proof of the statement which follows from a direct application of the comparison principle.

The study of situations with no preservation of log-concavity (for instance, if one wanted to enlarge the admissible class of reaction terms by dropping condition \ref{asu_technical} in the Main Assumption) would likely require developing a suitable asymptotic theory for entropy solutions to \eqref{eq:modelo1} which do not satisfy uniform gradient bounds. This goes beyond the scope of the present work. For this reason, our study does not cover the case of \emph{porous media flux-limited equations} as those studied in \cite{Calvo2016}, because such equations \emph{do not} preserve log-concavity. In contrast, the approach of this paper should be extendable to more general versions of \eqref{eq:modelo1}, such as the ones considered in \cite{Calvo2015} and \cite{Calvo2015survey} with $\varphi(u)=u$, as long as log-concavity is preserved by the flow. However, we have decided to restrict ourselves to the prototypical case of the relativistic heat equation for the sake of simplicity. On a different note, we mention that it would be interesting to investigate whether Theorems \ref{th:main_bump} and \ref{th:main_front} can be improved by establishing convergence results towards the profiles of the fronts traveling at minimal speed, in the spirit of the classical works \cite{Uchiyama,Bramson,Lau1985} concerning the case of linear diffusion. 

\textbf{Organization of the paper.} In Section \ref{sect:prel} we introduce some notations and preliminary notions that are needed for the sequel. In Section \ref{sec:inside_out} we discuss some relevant properties regarding the solutions of \eqref{eq:profile_intro}. In Section \ref{sec:logreg} we establish some regularity properties satisfied by log-concave entropy solutions of \eqref{eq:modelo1}. In Section \ref{sect:subs} we prove the existence of a suitable family of subsolutions for \eqref{eq:modelo1}. In Section \ref{sect:comparison} we prove the statements of Theorems \ref{th:main_bump} and \ref{th:main_front} regarding the convergence to $1$ of the solutions when $\lvert \sigma \rvert <\sigma^*$ and $0<\sigma<\sigma^*$ respectively. In Section \ref{sect:sup} we perform comparison arguments on frames traveling at speeds $\lvert \sigma \rvert>\sigma^*$ or $\sigma > \sigma^*$ and complete the proofs of Theorems \ref{th:main_bump} and \ref{th:main_front}. 

\textbf{Acknowledgements.}
J. Calvo and J. Campos have been partially supported by Grant C-EXP-265-UGR23 funded by Consejería de Universidad, Investigación e Innovación and ERDF/EU Andalusia Program; by Grant PID2022-137228OB-I00 funded by the Spanish Ministerio de Ciencia, Innovaci\'on y Universidades, MICIU/AEI/10.13039/501100011033 and ‘ERDF/EU A way of making Europe’; and by Grant QUAL21-011 (Modeling Nature) Consejer\'ia de Universidad, Investigacion e Innovacion of the Junta de Andalucía.
R.O.-B. acknowledges support from the Program Horizon Europe Marie Sklodowska-Curie Post-Doctoral Fellowship (HORIZON-MSCA-2023-PF-01). Grant agreement: 101149877. Project acronym: NFROGS. Part of this work was carried out during the three-months secondment period of R.O.-B. at the Departamento de Matemática Aplicada, Universidad de Granada, which he thanks for their hospitality. R.O.-B. is also a member of GNAMPA of INdAM. J. Calvo also acknowledges partial support from project NFROGS and thanks Dipartimento di Informatica, Universit\`a di Verona for their hospitality; part of this work was carried there while visiting R.O.-B.

%%%%%%%%%%%%

\section{Preliminaries}\label{sect:prel}
\renewcommand{\theequation}{\thesection.\arabic{equation}}
\renewcommand{\theremark}{\thesection.\arabic{remark}}
\setcounter{equation}{0}
Here we gather some notation and several known preliminary results and properties that are needed for the sequel.
\subsection{Notation and conventions}
The following notation and conventions are used in the paper:
\begin{itemize}
    \item Open, open-closed and closed-open intervals are denoted respectively as $]a,b[$, $]a,b]$ and $[a,b[$ (here $-\infty \leq a < b \leq \infty$) in order to avoid confusion with points $(a,b)$ in $\R^2$, which appear often in our study.
    \item The interval $[0,+\infty[$ is denoted as $\R_0^+$.
    \item Given $p \in [1,+\infty]$ and an interval $I \subset \R$, we denote by $L^p(I)^+$ the set of nonnegative functions (in the a.e. sense) in $L^p(I)$. When $I$ is open, local versions will be denoted by $L_{loc}^p(I)$. In a similar way with $\mathcal{D}(I)^+$, the set of positive test functions.
    \item For any real number $a$, we write $a^+:= \max\{a,0\}$,  $a^-:= -\min\{a,0\}$. this is not to be confused with approximate limits of functions in $BV$, see below.
    \item Given an interval $I \subset \R$, the associated indicator function is denoted as $\chi_I$.

    \item Given $F\in W^{1,\infty}$, we denote its Lipschitz constant by ${\rm Lip}\, (F)$.
    \item Inequalities and equalities involving measurable functions are understood in the a.e. sense unless otherwise specified.
\end{itemize}

\subsection{A primer on entropy solutions}
The purpose of this Subsection is to recall the main results regarding the well-posedness of \eqref{eq:modelo1} in suitable classes of entropy solutions. The functional framework introduced in \cite{Andreu2005elliptic,Andreu2005parabolic,Andreu2010FKPP} enables to deal with general equations of the form 
\begin{equation*}
u_t=\div {\bf a}\, (u,\nabla u) + F(u)
\end{equation*}
 such that the Lagrangian of ${\bf a}\, (z,\xi)$ -that is, $f(z,\xi)$ such that $\a(z,\xi)=\nabla_\xi f(z,\xi)$- grows linearly for $|\xi|\to \infty$. Since this paper focuses on \eqref{eq:modelo1}, for the sake of clarity and concreteness we shall adapt the presentation of the functional framework to that particular situation, in which the spatial dimension is one and the saturation mechanism is that of the relativistic heat equation. That is, we take
\begin{equation*}
{\bf a}(u,p):=\nu \,  \left(\frac{u\,  p}{\sqrt{|u|^2 + \frac{\nu^2}{c^2}|p|^2}} \right)\:.
\end{equation*}
 This is in the the line of the presentation in \cite{Andreu2012}; the general framework can be retrieved from the summaries given in e.g. \cite{Caselles2011bis,Carrillo2013,Calvo2015survey}. We note that for the rest of this subsection, regarding the well-posedness of \eqref{eq:modelo1}, the reaction term $F$ could simply be assumed to be Lipschitz continuous and such that $F(0)=0$. Let us introduce $\varphi(u):= c u$ to denote the saturated flux.
%%%%%%%%
\subsubsection{Reminder on one-dimensional functions of bounded variation}
We recall here some basic notation and properties for functions of bounded variation in dimension $1$ (see for instance \cite[Section 3.2]{Ambrosio}). Given $\Omega \subset \mathbb{R}$ an open set, the corresponding space of functions of bounded variation, denoted as $BV(\Omega)$, is defined as the space of functions $u \in L^1(\Omega)$ such that $Du$ is a finite Radon measure. Recall that the space of finite Radon measures is identified with the dual space of $\mathcal{C}_c(\Omega)$, that is, the space of continuous functions with compact support in $\Omega$. The distributional gradient $Du$ can be decomposed as $D^{\mathrm{ac}}u+D^s u$, where $D^{\mathrm{ac}} u$ is absolutely continuous with respect to the Lebesgue measure $\mathcal{L}^1$ and $D^s u$ is singular with respect to $\mathcal{L}^1$. By the Radon--Nikodym Theorem, one can write $D^{\mathrm{ac}} u=u' \mathcal{L}^1$ with $u'$ an integrable function on $\Omega$. As for $D^s u$, it can in turn be decomposed as the sum $D^c u+D^ju$, where $D^j u$ is the jump part of $D^s u$, which writes as
\[
D^j u=\sum_{x \in J_u} (u^+(x)-u^-(x))\delta_x,
\]
where $J_u$ is the jump set of $u$ (i. e., the set of $x \in \Omega$ such that $Du(\{x\})\not = 0$, which is countable) and $u^\pm(x)$ are the lateral limits of $u$ at the discontinuity points, defined by choosing a suitable representative of $u$, \cite[Theorem 3.28]{Ambrosio}. The measure $D^c u$ is the Cantor part of $D^s u$, defined as the restriction of the latter to $\Omega \setminus J_u$. By construction, the measures $D^{\mathrm{ac}} u$, $D^j u$ and $D^c u$ are mutually singular and therefore
\[
\lvert D u \rvert=\lvert D^{\mathrm{ac}}u \rvert+\lvert D^j u \rvert+\lvert D^c u \rvert,
\]
where given $\mu$ a Radon measure on $\mathbb{R}$, $\lvert \mu \rvert$ stands for the associated total variation measure.

We shall also use the following result, whose proof is standard:
\begin{lemma}
\label{lm:ibp}
Let $L>0$. Consider ${\bf z}\in W^{1,1}(0,L)$ and $v\in BV(0,L)$. Then:
\begin{enumerate}
\item The following construction defines a Radon measure ${\bf z} Dv$ via density:
\[
\langle \varphi, {\bf z} Dv \rangle := -\int_0^L \varphi v {\bf z}'\, dx - \int_0^L {\bf z} u \varphi'\, dx
,\quad \forall \varphi \in C_c^\infty(]0,L[).
\]

\item The following integration by parts formula holds:
\[
\int_0^L {\bf z} Dv + \int_0^L v(x) {\bf z}'(x)\, dx = {\bf z}(L) v^-(L)-{\bf z}(0) v^+(0)\:.
\]
\end{enumerate}
\end{lemma}
%%%%%%%%%%%%%%
\subsubsection{Several classes of truncation functions}
We will use in the sequel a number of different truncation functions. For $a <
b$ and $l \in \R$, let $T_{a,b}(r) := \max \{\min \{b,r\},a\}$, $ T_{a,b}^l =  T_{a,b}-l$.
We denote \cite{Andreu2005elliptic,Andreu2005parabolic}
\[
\begin{split}
\mathcal T_r & := \{ T_{a,b} \ : \ 0 < a < b \},  
\\
\mathcal{T}^+ & := \{ T_{a,b}^l \ : \ 0 < a < b ,\, l\in \R, \, T_{a,b}^l\geq 0 \},  
\\
\mathcal{T}^- & := \{ T_{a,b}^l \ : \ 0 < a < b ,\, l\in \R, \, T_{a,b}^l\leq 0 \},
\\
{\mathcal P} & := \{ p : [0, +\infty) \rightarrow \R : p \mbox{ is Lipschitz and } p'(s)=0 \, \mbox{for large enough}\, s \},
\\
{\mathcal P}^+ & := \{ p \in {\mathcal P} \ : \ p \geq 0 \}.
\end{split}
\]

We let $J_q(r)$ denote the primitive of $q$ for any real function $q$; i.e. 
\[\displaystyle J_q(r):=\int_0^r q(s)\,ds.\]

We need to consider the following function space
\[
TBV_{\rm r}^+(\R):= \left\{ w \in L^1(\R)^+  \ :  \ \ T_{a,b}(w) \in BV_{loc}(\R), \
\ \forall \ T_{a,b} \in \mathcal T_r \right\}.
\]
\begin{remark}
Using the chain rule for BV-functions, one can give a sense to $u'$ for a
function $u \in TBV_r^+(\R)$ as the unique function $v$ which
satisfies
\begin{equation*}
(T_{a,b}(u))' = v \1_{\{a < u  < b\}} \ \ \ \ \ {\mathcal
L}^1-a.e., \ \ \forall \ T_{a,b} \in \mathcal{T}_r.
\end{equation*}
We refer to \cite{Benilan1995} for details. As a consequence, if we are given $u \in TBV_r^+(\R)$, $S\in {\mathcal P}^+$ and $T=T_{a,b}^a$, we have $S(u)T(u)\in BV_{loc}(\R)$, with
\[
D(S(u)T(u)) = DJ_{T'S}(u)+ DJ_{TS'}(u)\:.
\]
\end{remark}
The following property will be useful in what follows:
\begin{lemma}\label{lemma:separation_TBV}
    Let $u \in L^1_{\mathrm{loc}}(\R)^+$ be such that $T_{a,b}(u) \in \mathrm{BV}_{\mathrm{loc}}(\R)$ for all $0<a<b$. If $u$ does not coincide with the null function in the a.e. sense, then there exists an interval $I$ along with a positive quantity $\alpha_I$ such that $u(x) \geq \alpha_I$ for a.e. $x \in I$.
\end{lemma}
\begin{proof}
By assumption, there must exist some $n^* \in \mathbb{N}^*$ such that the set $P^*:=\{x \in \R: u(x)>1/{n^*}  \}$ has positive measure. Consider now $u^*:=T_{1/{n^*},n^*}(u)$, which belongs to $\mathrm{BV}_{\mathrm{loc}}(\R)$. Known results from $BV$ theory (e. g. \cite[Theorem 3.78]{Ambrosio}) imply that, up to choosing a representative, $u^*$ is, up to a countable set, continuous on $[m,m+1]$ for all $m \in \mathbb{Z}$. By taking the (countable) union of $[m,m+1]$ on $m \in \mathbb{Z}$, it follows that $u^*$ is, up to choosing a representative, continuous on $\R$ away from a countable set. As a consequence, there exists $x_0 \in \R$ such that $u^*$ is continuous on $x_0$ and $u^*(x_0)>1/n^*$, as for otherwise the set $P^*$ would be included in the discontinuity set of $u^*$, and thus be of measure zero. Continuity implies that there exists $I \subset \R$ along with $\delta_I$ positive such that $u^*(x) \geq 1/n^*+\delta_I$ for all $x \in I$. By definition, $u=u^*$ on $I$, which proves the result.
\end{proof}

%%%%%%%%%%%
\subsubsection{Functional calculus}

 In order to define the notion of entropy solutions of
\eqref{eq:modelo1} we
need a functional calculus defined on functions whose truncations
are in $BV$. For that we need to introduce some functionals defined on functions of bounded variation \cite{Andreu2005elliptic,Andreu2005parabolic}. Let $\Omega$ be an open subset of $\R$ and consider $g: \Omega \times \R
\times \R \rightarrow \R_0^+$ a locally bounded Caratheodory function. We want to extend the functional 
\[
R_g(u):=\int_{\Omega} g(x,u(x), 
u'(x)) \, dx
\]
from $W^{1,1}(\Omega)$ to $BV(\Omega)$. Following e.g. \cite{DalMaso1980} we consider
the following functional:
\begin{equation}
\nonumber
\begin{array}{ll}
\displaystyle {\mathcal R}_g(u) := \int_{\Omega} g(x,u(x), 
u'(x)) \, dx + \int_{\Omega} g_\infty \left(x,
\tilde{u}(x),\frac{Du}{|Du|}(x) \right) \,  d\vert D^c
u \vert \\ \\
\qquad \qquad \displaystyle + \sum_{x \in J_u}\int_{u^-(x)}^{u^+(x)}
g_\infty \left(x, s, \frac{Du}{|Du|}(x) \right) \, ds,
\end{array}
\end{equation}
for $u \in BV(\Omega)$, 
being $\tilde{u}$
the approximated limit of $u$ (see e.g. \cite{Ambrosio}).
The recession
function $g_\infty$ of $g$ with respect to its third variable is defined by
\begin{equation*}
 g_\infty(x, z, \xi) = \lim_{t \to 0^+} t\, g \left(x, z, \xi/t
 \right).
\end{equation*}
It is convex and homogeneous of degree $1$ in $\xi$. 

The functional ${\mathcal R}_g(u)$ introduced in this way is the natural extension of $R_g(u)$ from $W^{1,1}(\Omega)$ to $BV(\Omega)$, in the sense that, under some additional assumptions, it can be shown to coincide with the relaxation of $R_g(u)$, see e.g. \cite{DeCicco2005}. We also consider  the following functional,  defined in $TBV_r^+(\R)$:
\[
\mathcal{R}(g,T)(u):=\mathcal{R}_g(T_{a,b}(u))+ \int_{[u\le a]} (g(x,u(x),0)-g(x,a,0))\, dx
\]
\[
+ \int_{[u\ge b]} (g(x,u(x),0)-g(x,b,0))\, dx\:.
\]
Let us now introduce $h: \R \times \R \rightarrow \R$ defined by 
$h(z,\xi):=\a(z,\xi) \xi$,
being $\a$ the flux in \eqref{eq:modelo1}. That is, we take
\[
h(z,\xi)=\frac{\nu |z| \xi^2}{\sqrt{z^2 +\frac{\nu^2}{c^2}\xi^2}}\:.
\]

\begin{definition}[measures $h(u, DT(u))$]
Let $u \in TBV_{\rm r}^+(\R)  \cap
L^\infty(\R)$  and $T = T_{a,b}^l\in {\mathcal T}^+ $. For each
$\phi\in \mathcal{C}_c(\R)$, $\phi \geq 0$, we define the Radon measure
$h(u, DT(u))$ by
\begin{equation}
\label{FUTab}
\begin{array}{c}
\displaystyle \langle h(u, DT(u)), \phi \rangle : = {\mathcal R}(\phi h,T)(u)= {\mathcal R}_{\phi h}(T_{a,b}(u))+
\displaystyle\int_{\{u \leq a\}} \phi(x)
\left( h(u(x), 0) - h(a, 0)\right) \, dx 
\\
 \displaystyle
\displaystyle  + \int_{\{u \geq b\}} \phi(x)
\left(h(u(x), 0) - h(b, 0) \right) \, dx.
\end{array}
\end{equation}
If $\phi\in \mathcal{C}_c(\R)$, we write $\phi = \phi^+ -
\phi^-$ 
and we define 
$$\langle h(u, DT(u)), \phi \rangle : =
\langle h(u, DT(u)), \phi^+ \rangle- \langle h(u, DT(u)), \phi^- \rangle.$$
\end{definition}

Note that, as a consequence of the results in \cite{DeCicco2005}, 
$\langle h(u, DT(u)), \phi \rangle$ is lower
semi-continuous in $TBV_r^+(\R)$ with respect to the 
$L^1(\R)$-convergence.

\begin{definition}[measures $h_S(u, DT(u))$]
 Let $S \in  \mathcal{P}^+$, $T \in \mathcal{T}^+$. Then we define $h_S(u,DT(u))$ as the Radon
measure given by (\ref{FUTab}) with $h_{S}(z,\xi) = S(z)
h(z,\xi)$. 
\end{definition}
%

%%%%%%%%%%%%%%%%%%%%%%
\subsubsection{Entropy solutions of the evolution problem}
The adequate concept of solution for \eqref{eq:modelo1} is that of entropy solutions. This was first introduced in \cite{Andreu2005elliptic,Andreu2005parabolic} for the equation without reaction term. Then the concepts of entropy sub- and supersolutions where introduced in \cite{Andreu2006}. The generalization of all those notions to the reaction-diffusion case was done in \cite{Andreu2010FKPP}. The main virtue of entropy solutions is that they enable a form of uniqueness for the evolution problem, which comes in the form of a contraction principle, 
c.f the existence and uniqueness results below (Theorems \ref{th:base} and \ref{th:linfty}). 

Given $T>0$, we shall study well-posedness for \eqref{eq:modelo1} in $Q_T:=]0,T[\times \R$. Let $L^1_{w}(0,T,BV(\R))$  be the space of weakly$^*$
measurable functions $w:[0,T] \to BV(\R)$ (i.e., $t \in [0,T]
\to \langle w(t),\phi \rangle$ is measurable for every $\phi$ in the predual
of $BV(\R)$) such that $\int_0^T \| w(t)\|_{BV} \, dt$ is finite. By  $L^1_{\mathrm{loc}, w}(0, T,
BV(\R))$ we denote the space of weakly$^*$ measurable functions
$w:[0,T] \to BV(\R)$ such that the map $t \in [0,T]\to \Vert
w(t) \Vert_{BV}$ is in $L^1_{\mathrm{loc}}(0, T)$.

\begin{definition} 
\label{def:espb}
Assume that $u_0 \in L^1_{\mathrm{loc}}(\R)^+$. A measurable function $u: Q_T \rightarrow \R$ is an
{\it entropy  solution} of \eqref{eq:modelo1} {in $Q_T$} with initial datum $u_0$ if the following conditions hold true:
\begin{itemize}
\item[(i)] 
{$u \in \mathcal{C}([0, T]; L^1_{\mathrm{loc}}(\R))$} and $u(0) = u_0$,

\item[(ii)] $T_{a,b}(u(\cdot))  \in L^1_{\mathrm{loc}, w}(0, T, BV_{loc}(\R))$ for all
$0 < a < b$, 

\item[(iii)] $F(u(t))\in L_{\mathrm{loc}}^1 (\R)$ for almost all $t>0$, 

\item[(iv)] \ $u_t =  (\a(u, u_x))_x + F(u)$ in $\mathcal{D}^\prime(Q_T)$,

\item[(v)] \ The following
inequality is satisfied
\begin{equation*}
\begin{array}{c}
\displaystyle \int_0^T\int_{\R} \phi
\, h_{S}(u,DT(u)) \, dt + \int_0^T\int_{\R} \phi\,  h_{T}(u,DS(u)) \, dt
\\ \\
\leq  \displaystyle\int_0^T\!\int_{\R}\! \Big\{ \!J_{TS}(u) \partial_t \phi - \a(u,  u_x)  \partial_x \phi 
\, T(u) S(u)\!\Big\} dxdt, 
\\ \\
+ \displaystyle \int_0^T\int_{\R} \phi\, S(u) T(u) F(u)\, dxdt\:,
\end{array}
\end{equation*}
 for truncation functions $S,  T \in \mathcal{T}^+$, and any  smooth function $\phi$ of
 compact support, in particular  those  of the form $\phi(t,x) =
 \phi_1(t)\rho(x)$, $\phi_1\in {\mathcal D}(0,T)$, $\rho \in
 {\mathcal D}(\R)$.
\end{itemize}
\end{definition}
\noindent
{This definition is a simplification of the original one in \cite{Andreu2005parabolic}, see \cite{Andreu2008,Andreu2010FKPP} for instance}; a related notion using the class $\mathcal{TSUB}$ can be found in \cite{Caselles2011bis}. Note that, whenever $F$ verifies our Main Assumption, item (iii) is a consequence of item (i).

This notion of entropy solution enables to establish an existence and uniqueness of solutions for \eqref{eq:modelo1} along the lines of \cite{Andreu2005parabolic,Andreu2010FKPP} that we state in the following result which is a special case of Theorem 3.4 in \cite{Andreu2010FKPP}. The additional properties are those in Theorem 3.10 of the same document.
 \begin{theorem}
\label{th:base}
Let $u_0 \in (L^1\cap L^\infty)(\R)^+$. Then there exists a unique entropy solution $u\ge 0$ of \eqref{eq:modelo1} in $Q_T$,
for every $T>0$, such that $u(t=0)=u_0$. It satisfies the following properties: 
\begin{enumerate}
\item If $u_0\le 1$, then $0\le u(t)\le 1$ for every $t\ge 0$.
\item
\label{it:base2}
Assume that $u_0$ is compactly supported and \eqref{eq:separated} holds. Then there holds that 
 \[
 \mbox{supp}\ u(t)= \mbox{supp}\ u_0 \oplus [-ct,ct]\ \quad \mbox{for every}\ t\ge 0.
 \]
\end{enumerate}
Furthermore, the following contraction principle holds: given initial data $u_0,\, v_0 \in (L^1\cap L^\infty)^+(\R)$ the associated entropy solutions $u,\, v$ satisfy
\begin{equation}
\label{eq:w-accretive}
\int_{\R} |u(t)-v(t)|\, dx \le e^{{\rm Lip}\, (F)\,  t}\int_{\R} |u_0-v_0|\, dx\quad \forall t\ge 0\:.
\end{equation}
\end{theorem}
Theorem \ref{th:base} is proved by using Crandall--Liggett's scheme \cite{Crandall1971}
and uniqueness is proved using Kruzhkov's doubling variables technique \cite{Kruzhkov1970,Carrillo1999}. Theorem \ref{th:base} can be extended to a certain class of non-integrable initial data. More precisely, we need the associated solutions to satisfy the following additional technical requirement:
\begin{definition}
\label{def:null_flux}
Let $u$ be an entropy solution of \eqref{eq:modelo1} in $Q_T$.
We say that $u$ has null flux at infinity if 
\[
 \lim_{R \to +\infty} \int_0^T \int_{\R} |\a(u(t),\partial_x u(t))| |\psi_R'(x)|\, dx dt = 0
\]
for all $\psi_R\in \mathcal{D}(\R)$ such that $0\le \psi_R \le 1$, $\psi_R(x)=1$ for $|x|\le R$, $\psi_R(x)=0$ for $|x|\ge R+2$, and $\| \psi'\|_\infty \le 1$.
\end{definition}
The condition of null flux at infinity can be guaranteed with additional hypotheses such as log-concavity, see e.g. Theorem \ref{th:ACM_log-concavity} below. The result below is obtained by combining Proposition 3.14 and Theorem 3.9 in \cite{Andreu2010FKPP}.
\begin{theorem}
\label{th:linfty}
Let $u_0 \in L^\infty(\R)^+$. Then there exists an 
entropy solution $u\ge 0$ of \eqref{eq:modelo1} in $Q_T$,
for every $T>0$, such that $u(t=0)=u_0$. Moreover, if $u_0 \leq 1$ then $u(t) \leq 1$ for every $t>0$. In addition, if $u$ and $v$ are entropy solutions of \eqref{eq:modelo1} with null flux at infinity and with initial data $u_0,\, v_0 \in L^\infty(\R)^+$ respectively, then \eqref{eq:w-accretive} holds. 
\end{theorem}
 
%%%%%%%%%%%%%%%%%%
\subsection{Comparison principles and the comoving equation}
Now we recall comparison principles involving sub- and supersolutions. Again, the results below hold for any $F$ which is merely Lipschitz with $F(0)=0$. We begin by giving a definition of entropy sub- and supersolutions:
\begin{definition}{\rm \cite{Andreu2006}}
A measurable function $u : Q_T \rightarrow \R_0^+$ is an entropy sub- (resp. super-) solution of 
\eqref{eq:modelo1} if $u \in C([0,T],L^1_{\mathrm{loc}}(\R))$,  $T_{a,b}^a(u) \in L_{\mathrm{loc},w}^1(0,T,BV_{loc}(\R))$ for every $0<a<b$, $\a(u,u_x)\in L^\infty(Q_T)$ and the following inequality is satisfied:
\begin{equation}
\label{eq:entropy_subsol}
\begin{array}{c}
\displaystyle \int_0^T\int_{\R} \phi \,
h_{S}(u,DT(u)) \, dt + \int_0^T\int_{\R} \phi\, h_{T}(u,DS(u)) \, dt
\\ \\
\geq  \displaystyle\int_0^T\int_{\R} \Big\{ J_{TS}(u) \partial_t \phi - \a(u, u_x) \partial_x \phi \
T(u) S(u)\Big\} dxdt
\\ \\
+ \displaystyle \int_0^T\int_{\R} \phi\, S(u) T(u) F(u)\, dxdt\:,
\end{array}
\end{equation}
(whereas for supersolutions we require
\begin{equation}
\label{eq:entropy_supersol}
\begin{array}{c}
\displaystyle \int_0^T\int_{\R} \phi\,
h_{S}(u,DT(u)) \, dt + \int_0^T\int_{\R} \phi\, h_{T}(u,DS(u)) \, dt
\\ \\
\leq  \displaystyle\int_0^T\int_{\R} \Big\{ J_{TS}(u) \partial_t \phi - \a(u, u_x)  \partial_x \phi\, \
T(u) S(u)\Big\} dxdt  \, 
\\ \\
+ \displaystyle \int_0^T\int_{\R} \phi\, S(u) T(u) F(u)\, dxdt
)
\end{array}
\end{equation}
for any $\phi \in \mathcal{D}(Q_T)^+$ and any truncations $T \in \mathcal{T}^+,\ S \in \mathcal{T}^-$.
\end{definition}
In particular, subsolutions (resp. supersolutions) to \eqref{eq:modelo1} satisfy (resp. with $\ge$)
\begin{equation*}
u_t \le (\a(u, u_x))_x{+F(u)} \quad \mbox{in}\ \mathcal{D}'(Q_T)\:.
\end{equation*}

The concept of null flux at infinity given in Definition \ref{def:null_flux} is readily extended to sub- and supersolutions. The following result is a special case of Theorem 3.8 in \cite{Andreu2010FKPP}:
\begin{theorem}
\label{th:subsuper}
Let $u$ be an entropy solution of \eqref{eq:modelo1} with associated initial datum $u_0 \in (L^1\cap L^\infty)(\R)^+$. Let $\bar u$ be an entropy supersolution of \eqref{eq:modelo1}, with initial datum $\bar u_0$, satisfying either:
\begin{itemize}

\item $\bar u_0 \in (L^1 \cap L^\infty)(\R)^+$ and $\bar u (t)\in BV(\R)$ for a.e. $t\in [0,T[$.

\item $\bar u_0 \in L^\infty(\R)^+$ and $\bar u (t)\in BV_{\mathrm{loc}}(\R)$ for a.e. $t\in [0,T[$. Moreover, both $u$ and $\bar u$ are assumed to have null flux at infinity.

\end{itemize}
Then,
\[
\int_{\R} (u(t)-\bar u(t))^+\, dx \le e^{{\rm Lip}\, (F)\, t}\int_{\R} (u_0-\bar u_0)^+\, dx\quad \forall t\in [0,T[\:.
\]
The same result is true if we take $u$ to be an entropy subsolution and $\bar u$ to be an entropy solution of \eqref{eq:modelo1}, with the regularity and integrability requirements as specified above.
\end{theorem}
We shall also need the following result, which allows us to compare when both sub/super solutions are non-integrable:

\begin{theorem}
\label{th:subsuper_bis}
Let $u$ be an entropy solution of \eqref{eq:modelo1} with null flux at infinity and associated initial datum $u_0 \in L^\infty(\R)^+$. 
Let $\bar u$ be an entropy supersolution of \eqref{eq:modelo1}, with initial datum $\bar u_0 \in L^\infty(\R)^+$, such that $\bar u (t)\in BV_{\mathrm{loc}}(\R)$ for a.e. $t\in [0,T[$. Assume moreover that $\bar u$ has null flux at infinity. Then,
\[
\int_{\R} (u(t)-\bar u(t))^+\, dx \le e^{{\rm Lip}\, (F)\, t}\int_{\R} (u_0-\bar u_0)^+\, dx\quad \forall t\in [0,T[\:.
\]
The same result is true if we take $u$ to be an entropy subsolution and $\bar u$ to be an entropy solution of \eqref{eq:modelo1}, with the regularity and integrability requirements as specified above.
\end{theorem}
The proof of Theorem \ref{th:subsuper_bis} is obtained by reproducing verbatim the steps in the proof of Theorem 3.8 of \cite{Andreu2010FKPP}.

\begin{remark}[Some specific subcases]
Given that the traveling wave solutions of \eqref{eq:modelo1} satisfy a form of the comparison principle, we can readily study some particular cases in which part of the main results readily hold true. In this line, the following observation will be useful in what follows. Let $u_0\ge 0$ be such that $u_0(x)=0$ for a.e. $x \geq 0$ and assume also that $u_0$ is strictly separated from one (i.e. there exists $\delta<1$ such that $u_0(x)\le \delta$ for a.e. $x\in \R$). Then, as observed in \cite[Proposition 3.4]{Campos2013}, given $\sigma>\sigma^*$, there holds that $\lim_{t\to +\infty} u(t,x+\sigma t) = 0$ uniformly on $x\in \R$. To prove this, it suffices to apply Theorem \ref{th:subsuper_bis} using $\mathfrak{u}_{\sigma^*}$ 
 as supersolution, which is enabled by the hypotheses on $u_0$. If, moreover, $u_0$ has compact support, as in Theorem \ref{th:main_bump}, then we can use $\mathfrak{u}_{\sigma^*}(-\cdot)$ as supersolution to get that $\lim_{t\to +\infty} u(t,x-\sigma t) = 0$ uniformly on $x\in \R$ for all $\sigma>\sigma^*$.
\end{remark}
\begin{remark}
    We note that in this paper we will always consider sub- and supersolutions which are (locally) of bounded variation and smooth within the interior of their support, as they arise from initial data which are log-concave within the interior of their support (see Theorem \ref{th:ACM_log-concavity} below). Thus, the regularity requirements in Theorems \ref{th:subsuper} and \ref{th:subsuper_bis} will always be met during the course of the document. This fact will often be used implicitly in the sequel.
\end{remark}
Let us now fix some $\sigma \ge 0$; we want to describe solutions $u$ of \eqref{eq:modelo1} in the frame which is moving at constant speed $\sigma$. Set $u(t,x)=v(t,x-\sigma t):=v^{(\sigma)}(t,\xi)$; the profile $v^{(\sigma)}$ satisfies 
\begin{equation}
\label{eq:comoving}
v^{(\sigma)}_t = \nu \, \left(\frac{v^{(\sigma)} (v^{(\sigma)})_\xi}{\sqrt{|v^{(\sigma)}|^2 + \frac{\nu^2}{c^2}|(v^{(\sigma)})_\xi|^2}} \right)_\xi +\sigma (v^{(\sigma)})_\xi+ F(v^{(\sigma)})\:.
\end{equation}
Stationary solutions of equation \eqref{eq:comoving} are either profiles of traveling waves in \eqref{eq:modelo1} with speed $\sigma>0$ or stationary waves when $\sigma=0$. In particular, they are global solutions of the profile equation \eqref{eq:start} below in a suitable sense. 

\begin{definition}\label{def:solution_movingframe}
Given $\sigma>0$, we say that $v^{(\sigma)} \in L^\infty(Q_T)$ is a solution of \eqref{eq:comoving} if $u(t,x):=v^{(\sigma)}(t,x-\sigma t)$ is an entropy solution of \eqref{eq:modelo1}.
\end{definition}
The existence results and comparison principles given in Theorems \ref{th:base}, \ref{th:linfty}, \ref{th:subsuper} and \ref{th:subsuper_bis} are readily translated for \eqref{eq:comoving}. The main virtues of \eqref{eq:comoving} are that we can exploit monotonicity properties in an easier way than with \eqref{eq:modelo1}, and also that traveling profiles amount to stationary solutions of \eqref{eq:comoving}.
%%%%%%%%%%%
\section{Some properties satisfied by traveling wave solutions of (\ref{eq:modelo1})}
\label{sec:inside_out}

 We collect in this section several results on traveling wave solutions for \eqref{eq:modelo1}. By a traveling wave we shall mean a solution of \eqref{eq:modelo1} that can be written as 
$$
u(t,x)=\mathfrak{u}(x+\sigma t)\:.
$$
Here $\mathfrak{u}=\mathfrak{u}(\xi)$ with $\mathfrak{u}: \R \to [0,1]$ a solution of the following ODE:
\begin{equation}
\label{eq:start}
\nu \left(\frac{\mathfrak{u}\, \mathfrak{u}'}{\sqrt{\mathfrak{u}^2 + \frac{\nu^2}{c^2}|\mathfrak{u}'|^2}} \right)' + \sigma \mathfrak{u}' + F(\mathfrak{u}) = 0\:.
\end{equation}
We say that $\mathfrak{u}$ is the wave profile and $\sigma\in \mathbb{R}$ is the wavespeed, which is an unknown in \eqref{eq:start}. It suffices to consider $\sigma\geq 0$ in what follows: if $\mathfrak{u}$ is a wave profile for $\sigma$ then $\mathfrak{v}(\xi)=\mathfrak{u}(-\xi)$ is a wave profile for $-\sigma$.

The existence of traveling wave solutions of \eqref{eq:modelo1} that qualify as entropy solutions was studied in \cite{Campos2013}. Their analysis was based on a representation of \eqref{eq:start} as a planar dynamical system. We recall their construction since it will be of use to us too. Setting $\bar u(\xi):=\mathfrak{u}(\xi)$ and 
\begin{equation}
\label{eq:r_def}
\overline{r}(\xi): = - \frac{\nu}{c} \frac{\overline{u}'(\xi)}{\sqrt{|\overline{u}(\xi)|^2
+ \frac{\nu^2}{c^2}|\overline{u}'(\xi)|^2}}.
\end{equation}
we arrive from \eqref{eq:start} to
\begin{equation}
\label{eq:ecuaciondif}
 \displaystyle  \left\{
\begin{array}{cl}
 \overline{u}'=  & \displaystyle - \frac{c}{\nu} \frac{\overline{r}
 \overline{u}}{\sqrt{1-\overline{r}^2}}, 
\\
 &
 \\
\displaystyle \overline{r}'=  & \displaystyle  \frac{\overline{r}}{\sqrt{1-\overline{r}^2}}
\left(\frac{c}{\nu}
\overline{r} - \frac{\sigma}{\nu} \right) + \frac{K(\overline{u})}{c }. 
\end{array}
\right. 
\end{equation}
 In \cite{Campos2013} only the range $(\bar u,\bar r)\in [0,1]\times [0,1]$ is considered, which amounts to look for solutions that are monotonically decreasing. However, \eqref{eq:ecuaciondif} can be considered over the full range $(\bar u,\bar r)\in [0,1]\times [-1,1]$ as well. Thanks to this representation,  we may use techniques from planar dynamical systems to construct traveling waves. The following statements summarize what is known about those.

\begin{theorem}
\label{th:camposI}
 There exists $0<\sigma^*\leq c$ such that the following statements hold true:
 \begin{enumerate}

 \item Assume that $0\leq \sigma<\sigma^*$. Then 
 \eqref{eq:start} has no regular, nonconstant solutions.
 
 \item Assume that either $\sigma>\sigma^*$ or $\sigma=\sigma^*$ with $\sigma^*<c$. Then \eqref{eq:start}  has a nonconstant regular solution $\mathfrak{u} \in C^{1,2}(\R,[0,1])$. This solution is unique modulo translations. Also, $\mathfrak{u}'(\xi)<0$ for each $\xi\in \R$ and hence it is decreasing. It has the following properties at infinity: $\mathfrak{u}(-\infty)=1$, $\mathfrak{u}(\infty)=0$ and $\mathfrak{u}'(-\infty)=\mathfrak{u}'(\infty)=0$.

\item Assume that $\sigma=\sigma^*=c$. Then \eqref{eq:start}  has a nonconstant regular solution $\mathfrak{u} \in C^{1,2}(]-\infty,0[,]0,1])$. This solution is unique modulo translations. Also, $\mathfrak{u}'(\xi)<0$ for each $\xi\in ]-\infty,0[$ and hence it is decreasing. It has the following limit properties: $\mathfrak{u}(-\infty)=1$, $\mathfrak{u}(0^-)>0$ and $\mathfrak{u}'(-\infty)=0$, $\mathfrak{u}'(0^-)=-\infty$.
 
 \end{enumerate}

\end{theorem}
\begin{proof}
Most of this is already contained in \cite{Campos2013}. The only fact that needs an additional explanation is related with the fact  that the analysis in \cite{Campos2013} is just concerned with profiles that are monotonically decreasing. The fact that there can be no smooth, nontrivial  profiles when $0\leq \sigma<\sigma^*$, regardless of their monotonicity properties, is a consequence of a more general statement that we prove below -cf Proposition \ref{pr:smooth_uniqueness1}.
\end{proof}

\begin{theorem}
\label{th:camposII}
The following statements hold true:
\begin{enumerate}
\item
\label{it:exist_caso_suave}
Let $\sigma>\sigma^*$, or let $\sigma=\sigma^*$ and assume that $\sigma^*<c$. Let $\mathfrak{u}$ be the corresponding solution of \eqref{eq:start} introduced in Theorem \ref{th:camposI}. Define $u(t,x)=\mathfrak{u}(x-\sigma t)$. Then $u$ is an entropy solution of \eqref{eq:modelo1} with null flux at infinity.

\item
\label{it:exist_caso_sharp}
Let $\sigma=\sigma^*=c$. Let $\mathfrak{u}$ be the corresponding solution of \eqref{eq:start} introduced in Theorem \ref{th:camposI}. Define 
\[
  u(t,x)=\left \{
 \begin{array}{ll}
  \mathfrak{u}(x-\sigma t) & \mbox{if}\ x-\sigma t<0 \\
  0  & \mbox{if}\ x-\sigma t\geq 0\:.
 \end{array}
\right.
\]
Then $u$ is an entropy solution of \eqref{eq:modelo1} with null flux at infinity.
\end{enumerate}
\end{theorem}
\begin{proof}
Again, most of this is already contained in \cite{Campos2013}. The null flux property follows as we have monotonicity for large $|\xi|$ at each end.
\end{proof}

\begin{proposition}
\label{pr:smooth_uniqueness1}
The only smooth, nontrivial entropy solutions of \eqref{eq:modelo1} having the traveling structure $u(t,x)=\mathfrak{u}(x-\sigma t)$ are the ones constructed in Theorem \ref{th:camposII}, point {\em \ref{it:exist_caso_suave}}.
\end{proposition}
\begin{proof}
Any such profile must come from a maximal orbit of \eqref{eq:ecuaciondif} joining two equilibrium points. The only admissible values for $\bar u$ at such equillibria are zero and one. All the possibilities for heteroclinic connections between $\bar u
=1$ and $\bar u=0$ were already exhausted by the analysis of \cite{Campos2013}, and are the ones described in the statement of Theorem \ref{th:camposII}, point {\em \ref{it:exist_caso_suave}}. To justify that there are no homoclinic connections with zero, we use that the vertical axis $\{u=0\}\times [-1,1]$ is a positively invariant set. Thus, homoclinic connections with zero that induce a continuous, nontrivial $u$ do not exist. To justify that there are no homoclinic connections with one, we just notice that no orbit has an $\omega$-limit point with $u=1$. This proves the statement.
\end{proof}

\begin{corollary}
\label{cor:unique}
Let $0 \leq \sigma<\sigma^*$. Then the only static solutions of \eqref{eq:comoving} which are supported on the full line and are regular are those corresponding to equilibrium points of \eqref{eq:start}, i.e. either $u\equiv 0$ or $u\equiv 1$.
\end{corollary}
\begin{proof}
Note that the only regular orbits whose support is the whole line are: i) equilibrium points or ii) those connecting two nondegenerate equilibria. However, when $\sigma<\sigma^*$ the second possibility does not occur, cf. the previous results. Thus the statement follows.
\end{proof}

\begin{remark}
Actually the former uniqueness results for wave profiles can be extended to the class of entropy solutions which are piecewise smooth. This is not needed for the present paper, although is of independent interest, i.e. it covers the case of the sharp, discontinuous waves in Theorem \ref{th:camposII}, point {\em \ref{it:exist_caso_sharp}}; it also justifies that there are no solitonic profiles for \eqref{eq:modelo1} that qualify as entropy solutions.

The ideas to show this are those already used to prove the uniqueness statement in \cite{Calvo2016}. For instance, let us show that there are no homoclinic connections with zero that proceed via jump discontinuities. Assume for simplicity that $\sigma \ge 0$ and say that we match zero with a nonnegative profile, having a jump discontinuity and the left end of its support -the matching at the left end cannot be continuous, as we just argued. Then such a jump cannot comply with the definition of entropy solution. This can be justified thanks to the characterization of entropy solutions given in \cite{Caselles2011} in terms of Rankine--Hugoniot conditions and vertical angles at the contact points; see \cite{Calvo2016} for a version adapted to traveling wave  profiles. A similar argument rules out homoclinic connections with one that proceed via jump discontinuities. The remaining possibilities can be handled likewise.
\end{remark}

%%%%%%%%%%
\section{Regularity properties via concavity estimates}
\label{sec:logreg}
The following is a standard property of concave functions:
\begin{lemma}
Let $]a,b[$ be a bounded  interval and let $u\in W^{1,\infty}(a,b)$ be concave. Then, the following estimate holds:
\[
|u'(x)|\le \frac{2\|u\|_\infty}{\min\{|x-a|,|x-b|\}}\:, \forall x\in ]a,b[.
\] 
\end{lemma}
Now, if we replace above ``$u$ Lipschitz and concave'' by ``$\log u$ Lipschitz and concave'' we obtain
\[
\left| \frac{u'(x)}{u(x)}\right| \le \frac{2\|\log u\|_\infty}{\min\{|x-a|,|x-b|\}}
\]
and hence 
\begin{equation}
\label{eq:log_estimate_v1}
|u'(x)|\le \frac{2\|\log u\|_\infty \| u \|_\infty}{\min\{|x-a|,|x-b|\}}\:, \forall x\in ]a,b[.
\end{equation}
If we take an initial configuration for \eqref{eq:modelo1} such that the above bound makes sense, in principle we can hope to get something similar dynamically in time. This was analyzed in \cite{Andreu2010FKPP} for a logistic reaction term. To get information when we have a more general reaction term, the following result is useful.
\begin{lemma}
\label{lemma:logconcave}
Let $0<u_0\le 1$ be log-concave and of class $C^2$ away from $u_0^{-1}(\{0,1\})$. Let the Main Assumption hold. Then the solution $u(t,x)$ of $u_t=F(u)$ with initial datum $u_0$ is such that $u(t,\cdot)$ is log-concave within the interior of its support.
\end{lemma}
The proof of Lemma \ref{lemma:logconcave} is based on the following:
\begin{lemma}\label{lemma:concave}
    Let $[a,b]$ be a bounded non-empty interval. Let $G \in \mathcal{C}^2(\R)$ be concave and nonnegative in $(-\infty,0)$ and such that $G(0)=0$. Let $v_0 \in \mathcal{C}^2([a,b],(-\infty,0))$ be concave and let $v$ be the solution of
    \begin{equation*}
        \begin{cases}
            v_t= G(v) &\mbox{ on } ]0,T[ \times [a,b],\\
            v(0)=v_0 &\mbox{ on } [a,b].
        \end{cases}
    \end{equation*}
    for some $T>0$. Then $v(t,\cdot)$ is concave and of class $C^2$ on $[a,b]$ and $v(t,x) \in (-\infty,0)$ for all $t \in [0,T[$ and $x \in [a,b]$.
\end{lemma}
\begin{proof}
     Notice that $v$ is such that $v(t,x) \in (-\infty,0)$ for all $t \in [0,T[$ and $x \in [a,b]$ due to the uniqueness of the initial value problem. Moreover, smooth dependence with respect to the initial conditions implies that $v(t,\cdot)$ is of class $C^2$ on $[a,b]$. Furthermore, $w:=v_{xx}$ verifies
     \begin{align*}
         w(t,x)&=\left( \int_0^t G(v(s,x))ds - v_0(x) \right)_{xx}=\left( \int_0^t G'(v(s,x))v_x(s,x)ds-(v_0)_x(x) \right)_x \\ &=\int_0^t (G''(v(s,x))(v_x)^2(s,x)+G'(v(s,x))v_{xx}(s,x))ds-(v_0)_{xx}(x)
     \end{align*}
     meaning that $w$ is differentiable with respect to $t$ and,
    \begin{equation*}
    w_t=G''(v)v_x^2+G'(v)v_{xx} \leq G'(v)w
    \end{equation*}
    since $G$ is concave. Moreover, notice that $w(0)=(v_0)_{xx} \leq 0$ on $[a,b]$ because $v_0$ is concave. Thus, for any $x \in [a,b]$ the function $w(\cdot,x)$ is a subsolution of the differential equation
    \begin{equation*}
        \begin{cases}
            \dot{z}=G'(v(\cdot,x))z &\mbox{ on } ]0,T[\\
            z(0)=0
        \end{cases}
    \end{equation*}
    which is solved uniquely by the constant function $0$ on $[0,T[$. Therefore, the comparison principle for ordinary differential equations implies that $w(t,x) \leq 0$ for all $t \in [0,T[$. Since $x \in [a,b]$ is arbitrary the result follows.
\end{proof}
\begin{proof}[Proof of Lemma \ref{lemma:logconcave}]
    Let us define the function
    \begin{equation*}
        v(t,x):= \begin{cases}
        \log(u(t,x)) &\mbox{ if } x \in \mathrm{supp}(u(t,\cdot)),\\
        0 &\mbox{ otherwise},
        \end{cases}
    \end{equation*}
    and notice that $v_0:=v(0,\cdot)$ is concave within the interior of its support. Take $[a,b]$ a non-empty closed bounded interval contained in the support of $u_0$ and notice that the comparison principle for differential equation implies that $u(t,\cdot)$ is positive on $[a,b]$ for all $t$. Moreover, one checks that
    \begin{equation*}
        v_t=\frac{u_t}{u}=\frac{F(u)}{u}=G(v),
    \end{equation*}
    on $]0,+\infty[ \times [a,b]$, where $G(v):=F(e^v)/e^v$. 
    We claim that $G(v)$ is a concave function for $v\in ]-\infty,0]$, which would entail that Lemma \ref{lemma:concave} can be applied (indeed, notice that $G(0)=0$). Actually, $G(v)=K(e^v)$, so that its first derivative is $K'(e^v) e^v$. This is a decreasing function of $v$ as per condition \ref{asu_technical} in the Main Assumption, which grants us the claimed concavity.
    
    Therefore, as a consequence of the concavity of $G$, one finds that $v(t,\cdot)$ is concave on $[a,b]$ for all $t$, which completes the proof as $[a,b]$ is an arbitrary interval contained in the support of $u_0$.
\end{proof}

Along these lines, we can state the following extension of a couple of results  proved in \cite{Andreu2010FKPP} (Propositions 3.14 and 3.15 there, here pertaining an arbitrary monostable $F$):
\begin{theorem}
\label{th:ACM_log-concavity}
Let an initial datum $u_0\in L^\infty(\R)$ be such that $0\le u_0\le 1$. Let $F$ verify the Main Assumption.
\begin{enumerate}
\item Assume further that $\mbox{supp}\ u_0$ is a bounded interval, such that $u_0$ is strictly separated from zero within it and log-concave in it. Then the entropy solution of \eqref{eq:modelo1} with $u_0$ as initial datum is log-concave in $\mbox{supp}\ u_0 \oplus [-ct,ct]$ for every $t>0$. Moreover, $u(t)$ is smooth within the interior of its support for all $t>0$.

\item Assume further that $\mbox{supp}\ u_0=]-\infty,0]$, such that $0< \alpha \le u_0(x)\le 1\, \forall x\in ]-\infty,0]$ and $u_0$ is log-concave in $]-\infty,0[$. Then there exists an entropy solution of \eqref{eq:modelo1} with $u_0$ as initial datum and the additional properties of being log-concave in $]-\infty,ct[$ and having null flux at infinity. Moreover, $u(t)$ is smooth within the interior of its support for all $t>0$.
\end{enumerate}
\end{theorem}
\noindent
Note that this is immediately translated to the comoving equation \eqref{eq:comoving}. All this follows as a mostly straightforward generalization of what is done in \cite{Andreu2010FKPP}: 
 In the line of \cite{Andreu2008}, performing the change of unknowns $z=\log u$ on \eqref{eq:modelo1},  we arrive from \eqref{eq:modelo1} to the equation 
\[
z_t= \nu \left(\frac{z_x}{\sqrt{1+\frac{\nu^2}{c^2}|z_x|^2}}\right)_x+\frac{\nu |z_x|^2}{\sqrt{1+\frac{\nu^2}{c^2}|z_x|^2}}+ \frac{F(e^z)}{e^z}\:.
\]
When the $F$-term is not present, the results in \cite{Giga} apply, which in particular ensure log-concavity of the original unknown $u$. We also have Lemma \ref{lemma:logconcave} which guarantees that the log-concavity of $u$ is preserved by the reaction term. Then we merge both contributions to the evolution operator via Trotter--Katto's theorem and product formula for the composite semigroup, as done in \cite{Andreu2010FKPP}. 

\medskip

Now let us elaborate on bounds like \eqref{eq:log_estimate_v1} to try to get quantitative estimates that hold dynamically in time.
\begin{lemma}
\label{lm:Lipschitz_estimates}
Let $0\le u_0 \le 1$ be strictly separated from zero within the interior of its support in the sense of \eqref{eq:separated}, such that $\log u_0$ is concave within the interior of its support. Assume either: 
\begin{itemize}
\item There holds that $\mbox{supp}\, u_0 = [a,b]$ and $u_0, \, \log u_0 \in W^{1,\infty}(]a,b[)$. Let $u(t)$ be the associated entropy solution of \eqref{eq:modelo1}.

\item There holds that $\mbox{supp}\, u_0 = ]-\infty,b]$ and $u_0, \, \log u_0 \in W^{1,\infty}(]-\infty,b[)$. Let $u(t)$ be the entropy solution of \eqref{eq:modelo1} described in Theorem \ref{th:ACM_log-concavity}.

\end{itemize}

Then, given $t>1$ and $\epsilon \in ]0,c[$, there is some $C>0$, depending only on $u_0$ and $\epsilon$, such that 
\[
|u_x(t,x)|\le C
\]
 for every $x\in \mathfrak{U}(\epsilon,t):=\mbox{supp}\ u_0 \oplus [-(c-\epsilon)t,(c-\epsilon)t]$.
\end{lemma}
\begin{proof}
Thanks to \eqref{eq:separated}, we have that $\mbox{supp}\ u(t)=  \mbox{supp}\ u_0 \oplus [-ct,ct]$, which, for fixed $t>0$, strictly contains the set $\mathfrak{U}(\epsilon,t)$. We want to use the bound \eqref{eq:log_estimate_v1} within this set. Since $\|u_0\|_\infty\le 1$, we can ensure that $\|u(t)\|_\infty\le 1$ for any $t\ge 0$. By the same token, $\log u(t)$ is bounded above by zero in $\R$, for any $t\ge 0$. We can provide a bound from below in sets of the form $\mathfrak{U}(\epsilon,t)$. Being $\epsilon \in ]0,c[$, fixed, the subsolutions constructed in \cite{Calvo2015} grant us with a lower bound of the form $u(t,x)\ge C e^{-\alpha t}$, which holds for $x\in \mathfrak{U}(\epsilon,t)$, where $C, \alpha >0$ depend only on $u_0$ and $\epsilon$. In this way, there exist $C_1,C_2>0$, only depending on $u_0$ and $\epsilon$, such that for any $t>0$, there holds that
\[
\|\log u(t)\|_{L^\infty(\mathfrak{U}(\epsilon,t))} \le C_1 +C_2 t\:.
\]
Therefore, for fixed $t>0$ and $x\in \mathfrak{U}(\epsilon,t)$, \eqref{eq:log_estimate_v1} implies that
\[
|u'(x)|\le \frac{2 (C_1 +C_2 t)}{\min \{x-(a-ct),x-(b+ct)\}}
\le \frac{2 (C_1 +C_2 t)}{\epsilon t}\:.
\]
The result follows.
\end{proof}
%
%%%%%%%%%%%%%%%%%%
\section{Subsolutions for the comoving equation}\label{sect:subs}

The main point of the strategy we shall follow is to perform comparisons in the comoving frame. We know from Proposition \ref{pr:smooth_uniqueness1} that only monotone traveling wave profiles of \eqref{eq:modelo1} are to be found. However, our aim here is to use suitable orbits of the planar diagram as initial data launching  solutions of the comoving PDE useful to our needs. The development below is an adaptation of the ideas leading to Theorem 2.4 in \cite{Medvedev2003}, see also \cite{Aronson1975}. 
\begin{lemma}
\label{lm:st_sbsl}
Consider $\sigma \le c$. Let $w:\R \to \R_0^+$ be such that $w(x)=\bar v(x) \chi_{]a,b[}(x)$, where $]a,b[$ is a bounded interval. Assume that $\bar v \in C^2(a,b)$ satisfies \eqref{eq:separated} in $[a,b]$. Assume further that  $V_a^+:=\lim_{x\to a^+} \bar v(x)>0$ and $V_b^-:=\lim_{x\to b^-} \bar v(x)>0$. Under these assumptions, consider the following two conditions:
\begin{enumerate}
\item
\label{it:1}
$\bar v$ is a static solution of \eqref{eq:comoving} in $]a,b[$,
\item 
\label{it:2}
The following vertical contact angle condition holds: 
\[
{\bf a}(w,w_x)_{|x=b^-}=-c V_b^-\quad \text{and}\quad  {\bf a}(w,w_x)_{|x=a^+}=c V_a^+.
\]
\end{enumerate}
Then {\em \ref{it:1}} together with 
 {\em \ref{it:2}} imply that $w$ is a static entropy subsolution of \eqref{eq:comoving}. 
\end{lemma}
\begin{proof}
We work with the original equation, hence we are to prove that \eqref{eq:entropy_subsol} holds true for our subsolution ansatz $u(t,x)=w(x-\sigma t)$. We elaborate on the various terms in the inequality to be checked. Since $u(t)$ is supported on the interval $[a+\sigma t,b+\sigma t]$ and is regular at the interior, the only singular terms arise as Dirac measures in space located at the jump points $a(t):=a+\sigma t$ and $b(t):=b+\sigma t$, which we shall denote by $\delta_{a(t)}$ and $\delta_{b(t)}$ respectively. In what follows we let $\phi \in \mathcal{D}(Q_T)^+$ and $T \in \mathcal{T}^+,\ S \in \mathcal{T}^-$.

To proceed we ellaborate on the various terms of \eqref{eq:entropy_subsol}. We start by 
\begin{equation}
\label{eq:first_spatial_term}
\begin{aligned}
\int_{Q_T} \textbf{a}(u,u_x)& \phi_x T(u) S(u) \, dx\, dt 
= \int_0^T \left(\int_{a(t)}^{b(t)} [{\bf a}(u,u_x) T(u) S(u)]\,  \phi_x \, dx \right)\, dt
\\
 = & - \int_0^T \int_{a(t)}^{b(t)}
\phi \, [{\bf a}(u,u_x) T(u) S(u)]_x\, dx\, dt 
\\
&+ \int_0^T \left( [\phi \, {\bf a}(u,u_x) T(u) S(u)]_{|(t,b(t)^-)} - [\phi \, {\bf a}(u,u_x) T(u) S(u)]_{|(t,a(t)^+)} \right)\, dt\:,
\end{aligned}
\end{equation}
where for the last step we used the integration by parts formula given in Lemma \ref{lm:ibp} -note that ${\bf a}(u,u_x) T(u) S(u)$ is regular enough within $]a(t),b(t)[$. We also compute 
\begin{equation}
\label{eq:first_temporal_term}
\frac{\partial}{\partial t} J_{TS} (u) = T(u) S(u) u_t \chi_{]a(t),b(t)[} + 
 \sigma J_{TS}(V_b^-)\delta_{b(t)}
-\sigma J_{TS}(V_a^+)\delta_{a(t)}\:.
\end{equation}
In this way, after integrating by parts,
\begin{align*}
\int_0^T \int_{\R} J_{TS}(u) \phi_t & - {\bf a}(u,u_x) \phi_x T(u) S(u)\, dx\, dt  
\\
 = & - \int_0^T \int_{\R} \partial_t J_{TS}(u)\phi  \, dx\, dt 
-\int_0^T \int_{a(t)}^{b(t)}  {\bf a}(u,u_x) \phi_x T(u) S(u)\, dx\, dt 
\\
 = & - \int_0^T \int_{a(t)}^{b(t)} \{\partial_t J_{TS}(u) - [{\bf a}(u,u_x) T(u) S(u)]_x\}\phi \, dx\, dt
\\
 & +\int_{Q_T} \phi \{T(V_a^+)S(V_a^+) c V_a^+\delta_{a(t)}+T(V_b^-)S(V_b^-) c V_b^-\delta_{b(t)}\}\, dx\, dt\:.
\end{align*}
Here we used \eqref{eq:first_spatial_term} in the last equality, combined with the vertical contact angle hypothesis {\it \ref{it:2}}.
Finally, using \eqref{eq:first_temporal_term},
\begin{align*}
\int_0^T \int_{\R} J_{TS}(u) \phi_t & - {\bf a}(u,u_x) \phi_x T(u) S(u)\, dx\, dt
\\
= & - \int_0^T \int_{a(t)}^{b(t)} \{T(u) S(u) u_t - [{\bf a}(u,u_x) T(u) S(u)]_x\}\phi \, dx\, dt 
\\
 & +\int_{Q_T} \phi \{T(V_a^+)S(V_a^+) c V_a^+\delta_{a(t)}+T(V_b^-)S(V_b^-) c V_b^-\delta_{b(t)}\}\, dx\, dt
\\
 & -\int_{Q_T}  \phi [ \sigma J_{TS}(V_b^-)\delta_{b(t)}
-\sigma J_{TS}(V_a^+)\delta_{a(t)}] \, dx\, dt\:.
\end{align*}
Apart from this, we compute, as in the proof of Proposition 1 in \cite{Andreu2006},
\[
h_T(u,DS(u))^s+h_S(u,DT(u))^s = \left((TS\varphi)(V_a^+)-J_{\varphi'TS}(V_a^+) \right) \delta_{a(t)}
\]
\[
+\left((TS\varphi)(V_b^-)-J_{\varphi'TS}(V_b^-) \right) \delta_{b(t)}\:,
\]
where we used the notation $\varphi(z)=cz$. The term corresponding to $F(u)$ does not bring any singular part. Therefore, we might collect all the singular terms in \eqref{eq:entropy_subsol}, grouping together those terms corresponding to the same Dirac measure. We are to check that the following holds at $x=a+\sigma t$:
\[
(TS\varphi)(V_a^+)-J_{\varphi'TS}(V_a^+) \ge \sigma J_{TS}(V_a^+) +c T(V_a^+)S(V_a^+) V_a^+\:.
\]
Likewise, we are to check that the following holds at $x=b+\sigma t$:
\[
(TS\varphi)(V_b^-)-J_{\varphi'TS}(V_b^-) \ge -\sigma J_{TS}(V_b^-) + cT(V_b^-)S(V_b^-) V_b^-\:.
\]
The inequality in $x=a+\sigma t$ reduces to
\[
-J_{\varphi'TS}(V_a^+) \ge \sigma J_{TS}(V_a^+)\:,
\]
which is automatically fulfilled. Doing the same at $x=b+\sigma t$, we are to check that
\[
-J_{\varphi'TS}(V_b^-) \ge -\sigma J_{TS}(V_b^-)\:, 
\]
which amounts to 
\[
-c\int_0^{V_b^-} T(s)S(s)\, ds \ge -\sigma \int_0^{V_b^-} T(s)S(s)\, ds\:.
\]
This is surely fulfilled if we assume that $c\ge \sigma$. In sum, the singular part of \eqref{eq:entropy_subsol} is thus fulfilled. 

As pertains the absolutely continuous part, note that
\[
h_T(u,DS(u))^{ac}+h_S(u,DT(u))^{ac} = T(u) \a(u,D_x^{ac} S(u))\, D_x^{ac} S(u) 
\]
\[
+ S(u) \a(u,D_x^{ac} T(u))\, D_x^{ac} T(u) \:.
\]
In that way, we are to check that
\begin{align*}
\int_{Q_T} \phi\, \a(u,u_x)\, D_x^{ac} (S(u)\, T(u))\, dx\, dt \ge & \int_{Q_T} \phi D_x^{ac} [\a(u,u_x) T(u) S(u)]\, dx\, dt
\\
& -\int_{Q_T}\phi T(u) S(u) u_t + \phi S(u) T(u) F(u) \, dx\, dt
\end{align*}
or equivalently
\begin{align*}
\int_0^T\int_{a(t)}^{b(t)} \phi T(u) S(u) u_t \, dxdt \ge &
\int_0^T\int_{a(t)}^{b(t)}  \phi \, T(u) S(u) [\a(u,u_x)]_x \, dx\, dt
\\
& + \int_0^T\int_{a(t)}^{b(t)}  \phi T(u) S(u) F(u) \, dx\, dt \:.
\end{align*}
In order for this to hold, it suffices to have.
\[
 u_t \le \a(u,u_x)_x + F(u)
\]
for each $t\in [0,T]$ and $x\in ]a(t),b(t)[$. This follows (with equality) thanks to  point \emph{\ref{it:1}} in the statement.
\end{proof}
Note that at this point we have no guarantee of being able to fulfill the conditions given in the former Lemma. The following results, which partially rely on previous ones that can be found in \cite{Campos2013}, bridge this gap; note that having $\sigma<\sigma^*$ implies in particular that $\sigma<c$. The main idea is to look at the side of the planar diagram below the curve that departs from $(1,0)$, which reaches a point $u^+(\sigma)$ on the axis $r=1$, see Figure \ref{Fig:proof_corollary} below.
\begin{proposition}
\label{pr:bocadillo_campero}
 Assume that $\sigma <\sigma^*$. Given $\overline{u}_0\in ]0,1[$, let $\overline{u}(\xi)$ be the solution of \eqref{eq:start} with data $\overline{u}(0)= \overline{u}_0$, $\overline{u}'(0)=0$. Then the following statements hold true:
 \begin{enumerate}
 \item\label{item:maximal} $\overline{u}(\xi)$ can be extended to a maximal interval containing zero and having the form $]T^-,T^+[$, where both ends are finite.

 \item\label{item:unimodal} $\overline{u}(\xi)$ is increasing for $\xi\in(T^-,0)$  and decreasing for $\xi\in (0,T^+)$ -hence it has a maximum at the origin. Moreover,
$\overline{u}'(\xi)\neq 0$ for $\xi\neq 0.$

\item\label{item:positive} There holds that $\min \{\overline{u}(T^-),\overline{u}(T^+) \}>0$. Moreover, $\overline{u}'(T^-)=\infty$ and $\overline{u}'(T^+)=-\infty$.

\item\label{item:log_concave} The map $\xi\in ]T^-,T^+[\to \log \overline{u}(\xi)$ is concave.

\item\label{item:support_size} We have that
\[
\lim_{\overline{u}_0\to 0}(T^+-T^-)=\int_{-1}^{1} \left (\frac{r}{\sqrt{1-r^2}}
\left(\frac{c}{\nu}
r - \frac{\sigma}{\nu} \right) + \frac{\kappa}{c } \right )^{-1}dr.
 \]
 \end{enumerate}

\end{proposition}
\begin{proof}
We divide the proof into a sequence of steps:

{\em Step 1: the auxiliary planar diagram.} We shall consider \eqref{eq:ecuaciondif} in the range $(\bar u, \bar r)\in [0,1]\times [-1,1]$, complemented with an initial condition of the form $(\overline{u}(0),\overline{r}(0))=(u_0,0)$. This provides a maximal solution
$(\overline{u},\overline{r}) :]T^-,T^+[\to ]0,1[\times ]-1,1[$. The component $\overline{u}$ solves \eqref{eq:profile_intro}.

\smallskip

{\em Step 2: properties on $\overline{r}$}. Let us begin by proving that $\xi\cdot \overline{r}(\xi)>0$ for all $\xi\in ]T^-,T^+[\backslash \{ 0 \}$. The other case being analogous, let us prove the statement on $[0,T^+[$. 
Notice that $\overline{r}(0)=0$ and
$\overline{r}'(0)=\frac{K(\overline{u}_0)}{c}>0$ by \eqref{eq:ecuaciondif}. Assume by contradiction that $\overline{r}(\xi_0)=0$ for some $\xi_0>0$ and $\overline{r}(\xi)>0$ for all $\xi \in ]0,\xi_0[$. This means that $\overline{r}'(\xi_0)\leq 0$, which is not possible since then we would find
$\overline{r}'(\xi_0)=\frac{K(\overline{u}(\xi_0))}{c}>0$ by \eqref{eq:ecuaciondif}. Notice that this proves the statement {\em \ref{item:unimodal}}, according to \eqref{eq:r_def}.

Let us now prove that $\overline{r}$ is increasing. For that purpose, we  use the fact that $\overline{r}$ is smooth and $\overline{r}'(0)>0$. Assume by contradiction that there exists $\xi_0>0$ such that $\overline{r}'(\xi_0)=0$ and $\overline{r}'(\xi)>0$ for all $\xi \in [0,\xi_0[$. This implies that $\overline{r}''(\xi_0)\leq 0$. By differentiating the second equation in \eqref{eq:ecuaciondif} and removing the summing terms which are multiplicated by $\overline{r}'(\xi_0)$ we obtain that
\[
\overline{r}''(\xi_0)=\frac{K'(\overline{u}(\xi_0))}{c }\overline{u}'(\xi_0),
\]
which is not possible, since $K'(\overline{u}(\xi_0))<0$ by the Main Assumption but 
\[
\overline{u}'(\xi_0)=- \frac{c}{\nu} \frac{\overline{r}(\xi_0)
 \overline{u}(\xi_0)}{\sqrt{1-\overline{r}^2(\xi_0)}}<0\:.
 \]

\smallskip

{\em Step 3: behavior at both ends of the maximal interval.} The properties on $\overline{u}$ and $\overline{r}$ imply that the limits of these functions at $T^\pm$ exist and are finite. Let us now prove that $-\infty<T^-<T^+<+\infty$.

Let us assume by contradiction that $T^+=+\infty$ and set
$\overline{u}_\infty:=\overline{u}(\infty)$ and $\overline{r}_\infty:=\overline{r}(\infty)$. Notice that
$(\overline{u}_\infty,\overline{r}_\infty)$ belongs to the boundary of $]0,1[\times ]-1,1[$, as the interior does not contain equilibrium points of \eqref{eq:ecuaciondif}. By taking a sequence $\xi_n\to \infty$ such that $\overline{r}'(\xi_n)\to 0$ and passing to the limit in \eqref{eq:ecuaciondif} one obtains
\begin{equation}\label{eq:equation_infty}
\frac{\overline{r}_\infty}{\sqrt{1-\overline{r}_\infty^2}}
\left(\frac{c}{\nu}
\overline{r}_\infty - \frac{\sigma}{\nu} \right) + \frac{K(\overline{u}_\infty)}{c }=0.
\end{equation}
Notice now that if we had that $\overline{u}_\infty>0$ then $\overline{r}_\infty=\pm 1$, but the latter is impossible by \eqref{eq:equation_infty}. Thus, we must have $\overline{u}_\infty=0$.

At this point, we impose the condition $0\leq \sigma<\sigma^*$. Such a condition implies that the equation on $r$
\begin{equation*}
 \frac{r}{\sqrt{1-r^2}}
\left(\frac{c}{\nu}
r - \frac{\sigma}{\nu} \right) + \frac{\kappa}{c }=0, 
\end{equation*}
does not have any roots in $]-1,1[$, see \cite[Proposition 2.2]{Campos2013}. Therefore, one must have
$(\overline{u}_\infty,\overline{r}_\infty)=(0,\pm 1)$, but this is again impossible by \eqref{eq:equation_infty}. Thus, we have proven that $T^+<+\infty$. With an analogous argument, one obtains that $T^->-\infty$. This proves the statement {\em \ref{item:maximal}}.

Let us now prove the statement {\em \ref{item:positive}}. Assume by contradiction that $\overline{u}(T^+)=0$. Uniqueness of solutions implies that it not possible to have $\overline{r}(T^+) \in ]-1,1[$, as the set $\{0\} \times ]-1,1[$ gives rise to solutions which do not leave the axis $\overline{u}=0$. The case $\overline{r}(T^+)=1$ is not possible by \cite[Lemma 2.3]{Campos2013} and the case $\overline{r}(T^+)=1$ is excluded in a similar fashion. This proves that $\overline{u}(T^+)>0$ and the proof that $\overline{u}(T^-)>0$ works in the same fashion.

\smallskip

{\em Step 4: log-concavity.} A computation shows that
\[
(\log \overline{u})^{''}=-\frac{c}{\nu} \frac{\overline{r}'}{(1-\overline{r}^2)^{3/2}}
\]
which is negative since $\overline{r}$ is increasing. This proves the statement {\em \ref{item:log_concave}}.

\smallskip

{\em Step 5: estimates on support size}. Note that the expression
\[
\frac{r}{\sqrt{1-r^2}}
\left(\frac{c}{\nu}
r - \frac{\sigma}{\nu} \right) + \frac{\kappa}{c }
\]
is bounded from below by a positive quantity, since it does not have any roots on $]-1,1[$ as pointed out above. From this fact one obtains the existence of $\varepsilon>0$ such that for all
$|u_*|<\varepsilon $ the expression
\[
\frac{r}{\sqrt{1-r^2}}
\left(\frac{c}{\nu}
r - \frac{\sigma}{\nu} \right) + \frac{K(u_*)}{c }
\] is larger than some quantity $\delta>0$ which depends only on $\varepsilon$. As a consequence, by writing
\begin{equation}
\label{eq:difference_times}
T^+-T^-=\int_{T^-}^{T^+}d \xi=\int_{T^-}^{T^+} \frac{\overline{r}'(\xi)}{\overline{r}'(\xi)}d\xi
\end{equation}
and using that the maximum of $\overline{u}$ is attained at $\xi=0$ one obtains
$$
\frac{\overline{r}(\xi)}{\sqrt{1-\overline{r}^2(\xi)}}
\left(\frac{c}{\nu}
\overline{r}(\xi) - \frac{\sigma}{\nu} \right) + \frac{K(\overline{u}_0)}{c }\leq \overline{r}'(\xi)
\leq  \frac{\overline{r}(\xi)}{\sqrt{1-\overline{r}^2(\xi)}}
\left(\frac{c}{\nu}
\overline{r}(\xi) - \frac{\sigma}{\nu} \right) + \frac{\kappa}{c }.
$$
By replacing the second equation in \eqref{eq:ecuaciondif} in the denominator of the integrand in \eqref{eq:difference_times} and performing the change of variables $r=\overline{r}(\xi)$ it follows
 \[
\int_{-1}^{1} \left (\frac{r}{\sqrt{1-r^2}}
\left(\frac{c}{\nu}
r - \frac{\sigma}{\nu} \right) + \frac{\kappa}{c } \right )^{-1}dr \leq T^+-T^-\leq \int_{-1}^{1} \left (\frac{r}{\sqrt{1-r^2}}
\left(\frac{c}{\nu}
r - \frac{\sigma}{\nu} \right) + \frac{K(\overline{u}_0)}{c } \right )^{-1}dr.
 \]
From this fact one obtains the statement {\em \ref{item:support_size}}, as the integrands are uniformly bounded by $\frac{1}{\delta}$ provided that 
$\overline{u}_0<\varepsilon $.

\end{proof}

\begin{figure}
  \centering
\includegraphics[width=0.9\textwidth]{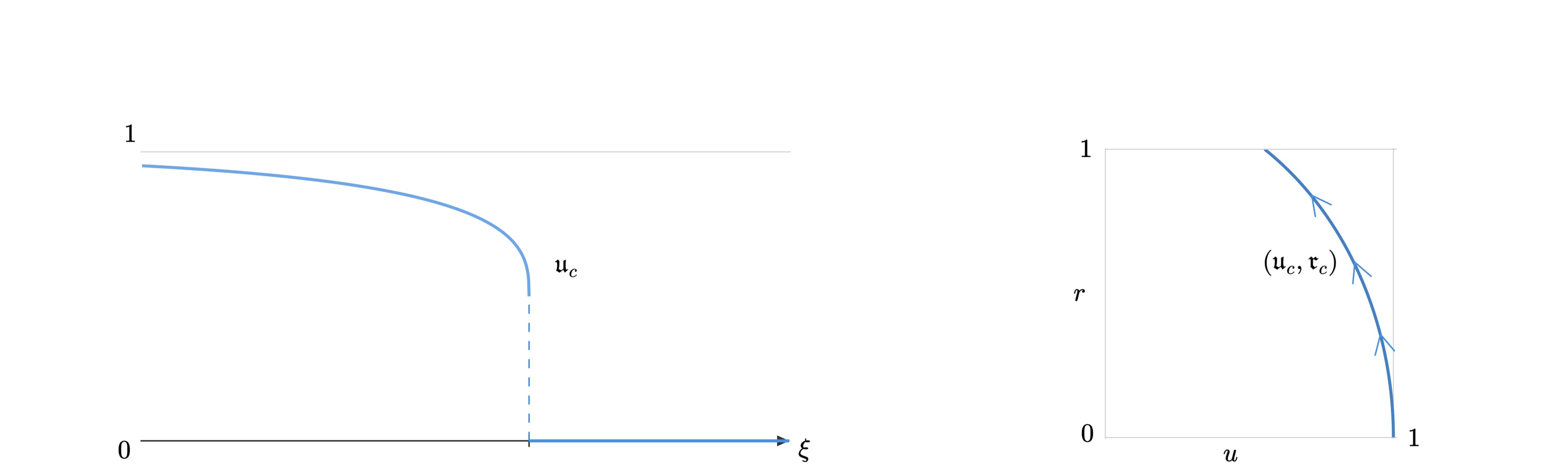}
\includegraphics[width=0.9\textwidth]{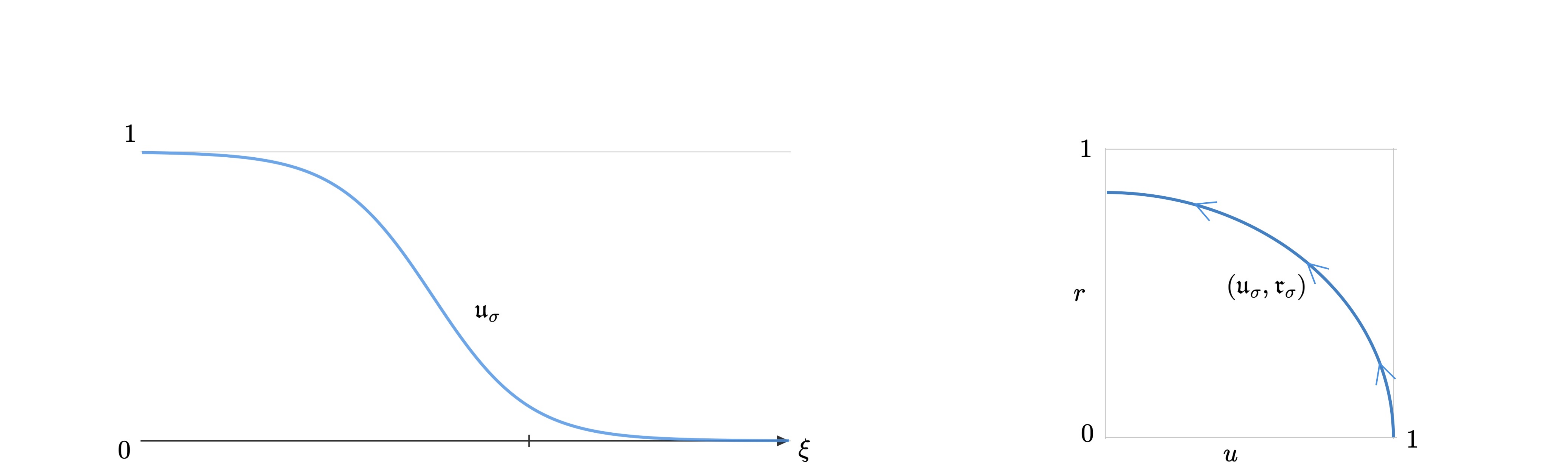}
\caption{Representation of the entropy traveling wave solutions to \eqref{eq:modelo1} and the associated orbits of the planar diagram \eqref{eq:ecuaciondif}. The images above represent the case $\sigma=\sigma^*=c$ while the images below represent the case in which $\sigma > \sigma^*=c$ or $\sigma \geq \sigma^* < c$. The functions $\mathfrak{r}_c$ and $\mathfrak{r}_\sigma$ are defined from $\mathfrak{u}_c$ and $\mathfrak{u}_\sigma$ respectively as in \eqref{eq:r_def}.}
\label{Fig:wave_profiles}
\end{figure}

 Proposition \ref{pr:bocadillo_campero} readily implies the following:
\begin{corollary}
\label{cor:nice_subsols}
Let $\sigma <\sigma^*$. Then there exists a static subsolution $0\le w_\sigma \le 1$ of \eqref{eq:comoving}, for the given value of $\sigma$, such that: (i) $w_\sigma$ is supported on a bounded interval and is log-concave within the interior its support and (ii) $w_\sigma$ has jump discontinuities at both interfaces with zero, where the contact angles are both vertical.
\end{corollary}

\begin{figure}
  \centering
\includegraphics[width=1\textwidth]{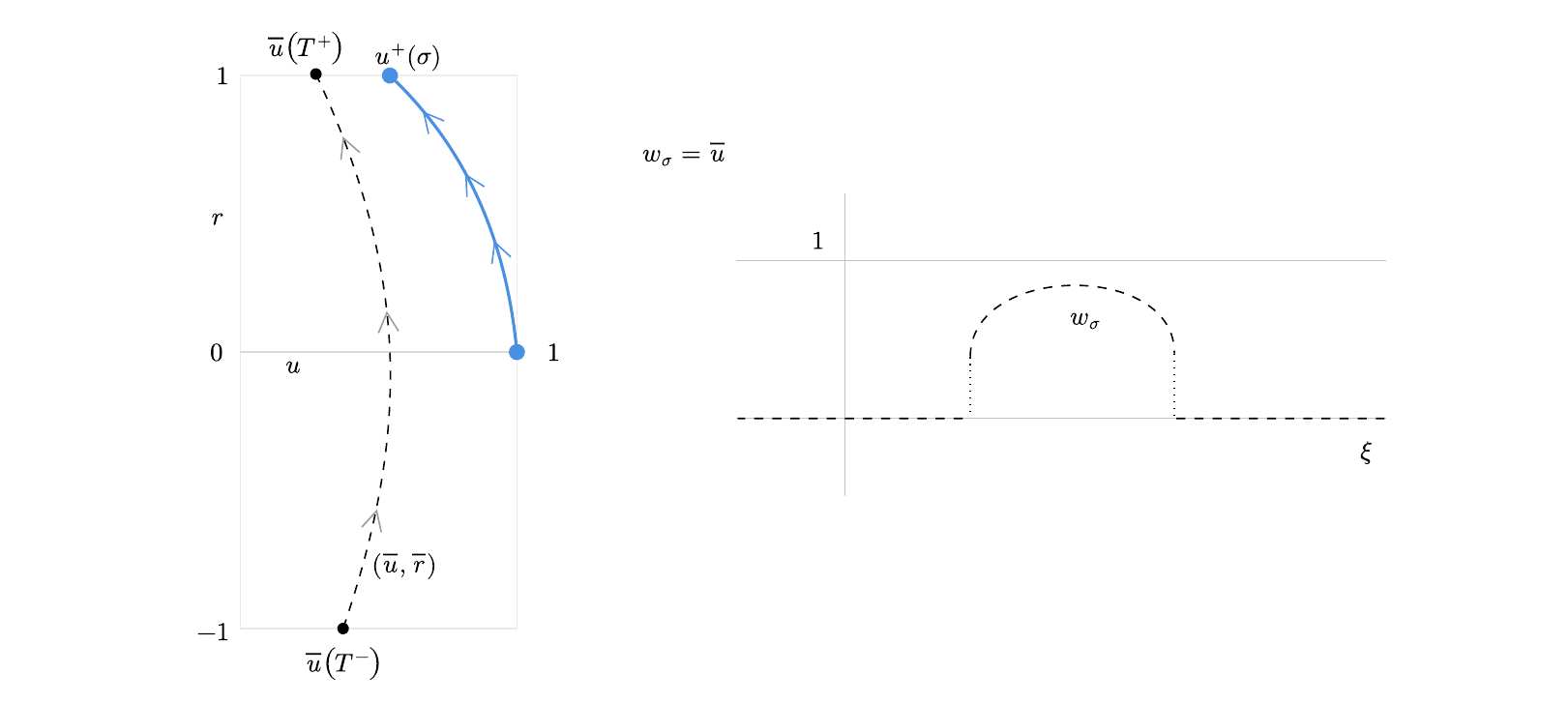}
\caption{
Illustration of the idea behind the construction in Proposition \ref{pr:bocadillo_campero} and Corollary \ref{cor:nice_subsols}. The line connecting the point $(0,1)$ with $(u^+(\sigma),1)$ represents the corresponding solution of the system, which by monotonicity lies above $\overline{u}$.}
\label{Fig:proof_corollary}
\end{figure}
%%%%%%%%
%
\begin{corollary}
\label{cor:2.4}
Let $\sigma=0$. Then the following statements hold true:
\begin{enumerate}
\item 
Consider a static subsolution $w_0$ of \eqref{eq:comoving} given by a solution of \eqref{eq:ecuaciondif} as in Corollary \ref{cor:nice_subsols}. 
Assume that $\|w_0\|_\infty<1$.  Then the size of the support of such subsolution is bounded above by $\frac{2 c}{K(\|w_0\|_\infty)}$.

\item 
\label{lm:2.4_it2}
Let $\alpha\in ]0,1[$ be given. Then, there is a static subsolution $w_0$ of \eqref{eq:comoving} such that $\|w_0\|_\infty \le \alpha$. This subsolution has connected support and verifies that $|\mbox{supp} \, w_0| \le \frac{2 c}{K(\alpha)}$.

\end{enumerate}
\end{corollary}
\begin{proof}
This is a consequence of the estimates already given in the proof of Proposition \ref{pr:bocadillo_campero}, {\em Step v}. When $\sigma=0$, we have that
\[
T^+-T^-\le \int_{-1}^{1} \frac{c \, 
dr}{K(\tilde u(r))}
\le \frac{2 c}{K(\|w_0\|_\infty)}\:.
\]
Both statements follow easily from here. 
\end{proof}
%
%%%%%%%%%%%%%%
\section{The comparison technique}\label{sect:comparison}
The purpose of this section is to prove that invasion takes place for equation \eqref{eq:modelo1} and that it is seen for frames traveling at speeds below the critical speed $\sigma^*$. The statement is first proven in the standing frame, where the log-concavity plays a central role. The statement for frames with positive speeds can be deduced from the statement in the standing frames by performing a change of space variables.
\subsection{The case of zero wavespeed}
We discuss first the case of $\sigma=0$ with suitable initial data. Afterwards we will handle the general case.

\begin{proposition}
\label{pr:fundamental_comparison}
Fix $\sigma=0$. Let $w_0$ be a static subsolution of \eqref{eq:comoving} as in Lemma \ref{lm:st_sbsl}. Let $u(t)$ be the solution of \eqref{eq:modelo1} with initial datum $w_0$. Then $u(t)$ converges to one as $t\to \infty$, monotonically and uniformly over compact sets. 
\end{proposition}
\begin{proof}
Note that, as $\sigma=0$, \eqref{eq:modelo1} and \eqref{eq:comoving} agree. 
We split the argument into several steps:

{\em Step 1: monotonicity of the evolution.} We have that both $w_0$ as static subsolution and $u(t)$ belong to $L^1(\R)$ for each time instant; this follows from Theorem \ref{th:base}. Thus we can use the comparison principle for $L^1$ data given in Theorem \ref{th:subsuper}, which holds for \eqref{eq:comoving} as well. This comparison principle ensures that $u(t,x)\ge w_0(x)$ a.e. $x\in \R$, for every $t\ge 0$. By the same token, we can pick any $\bar t>0$ and show that $u(t+\bar t,x)\ge u(t,x)$ a.e. $x\in \R$, for every $t\ge 0$. We can now pass to the limit of large times as follows. Fix $L\in \mathbb{N}^*$. Choose an increasing sequence of times $(t_n)_{n \in \mathbb{N}}$. Then $u(t_n,\cdot)\chi_{[-L,L]}(\cdot)$ is an nondecreasing and bounded sequence in $L^1(-L,L)$. Thus we can use the Monotone Convergence Theorem to ensure that this sequence has a limit in $L^1(-L,L)$. Since we can do the same thing for increasing values of $L$, we can now construct the associated diagonal sequence. By the monotonicity properties of $t\mapsto u(t,x)$, the limit $\tau$ obtained in this way is well defined in $L_{\mathrm{loc}}^1(\R)\cap L^\infty(\R)$ and independent of the chosen sequences of times. We thus define
\[
0\le \tau(x):=\lim_{t\to \infty} u(t,x)\le 1, \quad a.e. \ x\in \R.
\]

\smallskip
{\em Step 2: Lipschitz bounds and passage to the limit.} Here we use the regularity estimates of Section \ref{sec:logreg}. Note that
$u(t)$
is log-concave within the interior of its spatial support thanks to Theorem \ref{th:ACM_log-concavity} and this property passes to the limit of large times. Now we apply Lemma \ref{lm:Lipschitz_estimates}: we have that, for any $\epsilon>0$,
\begin{equation}\label{eq:bound_derivative}
\left|u_x(t,x)\right|\le C(\epsilon),\quad x\in \mbox{supp}\ w_0 \oplus [-(c-\epsilon)t,(c-\epsilon)t].
\end{equation}
This enables to pass to the limit $t\to +\infty$ uniformly on fixed compact sets in space (e.g. via Ascol\'i--Arcel\'a). In particular, the limit $\tau$ is locally Lipschitz continuous.

\smallskip
{\em Step 3: Parabolic regularity and the limit equation.} Now we justify that $\tau$ is an entropy solution of \eqref{eq:comoving}. Theorem \ref{th:ACM_log-concavity} already justifies that the evolution is smooth within the interior of its support; we show now that we can have uniform control over the derivatives. Let us fix some interval $[-L-1,L+1]$. By restricting to such interval, we can write \eqref{eq:modelo1} as 
\begin{equation}
\label{eq:uparabolic}
    u_t = \textbf{a}_u(u,\, u_x)u_x+\textbf{a}_p(u, \, u_x)u_{xx}   + F(u)\:.
\end{equation}
Notice that, whenever $u$ or $p$ are different from zero we have
\begin{equation*}
    \textbf{a}_p(u,p)=\frac{\nu u^3}{\left(u^2+\frac{\nu^2}{c^2}p^2 \right)^{\frac{3}{2}}},
\end{equation*}
which implies that there exist positive quantities $\lambda$, $\Lambda$ and $t_L$ such that
\begin{equation}\label{eq:ellipticity_and_growth}
    \lambda \leq \textbf{a}_p(u(t,x),u_x(t,x)) \leq \Lambda \quad \mbox{ for all } (t,x) \in [t_L,+\infty[ \times [-L-1,L+1],
\end{equation}
due to \eqref{eq:bound_derivative} along with the fact that $a_L \leq u \leq 1$ on $[t_L,+\infty[ \times [-L-1,L+1]$ for some $a_L>0$. Similarly, there exists a positive quantity $\Lambda'$ such that
\begin{equation}\label{eq:growth_bis}
    \lvert \textbf{a}_u(u(t,x),u_x(t,x)) \rvert \leq \Lambda' \quad \mbox{ for all } (t,x) \in [t_L,+\infty[ \times [-L-1,L+1].
\end{equation}
Estimates \eqref{eq:ellipticity_and_growth} and \eqref{eq:growth_bis} imply that \eqref{eq:uparabolic} is a nondegenerate quasilinear parabolic equation uniformly in time. As a consequence, since $\lvert u_x \rvert$ is bounded on $[t_L,+\infty[ \times [-L-1,L+1]$ by \eqref{eq:bound_derivative}, one can apply an interior parabolic regularity result due to Ladyzhenskaya, Solonnikov and Uraltseva \cite[Theorem 5.1, Chapter VI]{Ladyzhenskaya_parabolic} in order to get the uniform Schauder estimate
\begin{equation*}
   \lVert u_x  \rVert_{\mathcal{C}^{0,\alpha}([t_L, +\infty[ \times [-L-1/2,L+1/2])}<+\infty,
\end{equation*}
for some $\alpha \in (0,1)$. This readily implies
\begin{equation*}
    \lVert u \rVert_{\mathcal{C}^{0,\alpha}([t_L , +\infty[ \times [-L-1/2,L+1/2])}<+\infty,
\end{equation*}
due also to the fact that 
\begin{equation}
\label{eq:limit_tau_t_sub_0}
\lim_{t \to +\infty}u_t(t,x) =0 \quad \mbox{ for all } x \in [-L-1,L+1],
\end{equation}
as $t \to u(t,x)$ is non-decreasing and bounded by $1$. Therefore, 
\begin{equation*}
    \lVert F \circ u \rVert_{\mathcal{C}^{0,\alpha}([t_L , +\infty[ \times [-L,L])}<+\infty,
\end{equation*}
\begin{equation*}
    \lVert \textbf{a}_u(u(\cdot,\cdot),u_x(\cdot,\cdot)) \rVert_{\mathcal{C}^{0,\alpha}([t_L , +\infty[ \times [-L,L])}<+\infty,
\end{equation*}
\begin{equation*}
    \lVert \textbf{a}_p(u(\cdot,\cdot),u_x(\cdot,\cdot)) \rVert_{\mathcal{C}^{0,\alpha}([t_L , +\infty[ \times [-L,L])}<+\infty.
\end{equation*}
As a consequence, \eqref{eq:uparabolic} can be regarded as a linear parabolic equation with smooth coefficients and source term which are bounded uniformly in time, Hölder continuous and elliptic. Thus, one can now apply standard Sobolev estimates (see e. g. \cite[Chapter IV, Theorem 9.1]{Ladyzhenskaya_parabolic}) in order to get, after a usual bootstrap argument
\begin{equation*}
    \lVert u_{xx}  \rVert_{\mathcal{C}^{0,\alpha}([t_L , +\infty[ \times [-L-1/2,L+1/2])}<+\infty,
\end{equation*}
and
\begin{equation*}
\lVert u_t  \rVert_{\mathcal{C}^{0,\alpha}([t_L , +\infty[ \times [-L-1/2,L+1/2])}<+\infty.
\end{equation*}
Hence, by Arzelà-Ascoli's Theorem, we obtain
\begin{equation}
\label{eq:limit_tau_x_sub}
(u(t,\cdot),u_x(t,\cdot),u_{xx}(t,\cdot)) \to (\tau,\tau',\tau'') \quad \mbox{ uniformly in } [-L,L] \mbox{ as } t \to +\infty,
\end{equation}
as well as
\begin{equation}\label{eq:limit_tau_t_sub}
    u_t \to 0 \mbox{ uniformly in } [-L,L] \mbox{ as } t \to +\infty,
\end{equation}
due to \eqref{eq:limit_tau_t_sub_0}. Thus, by sending $t$ to $+\infty$ in \eqref{eq:comoving} for $u$ and then using \eqref{eq:limit_tau_x_sub} and \eqref{eq:limit_tau_t_sub} we get that $\tau$ is a classical static solution of \eqref{eq:modelo1} on $[-L,L]$ and hence on $\mathbb{R}$ since $L$ is arbitrary.  

\smallskip
{\em Step 4: Identification of the limit.} We rule out the possibility of having $\tau=0$, since we obtain $\tau$ as the limit of a monotonically increasing sequence starting from a nonnegative initial datum. Actually, $\tau$ is supported on the full line, due to Theorem \ref{th:base}, item {\em \ref{it:base2}} as well as the previous statement. Taking into account these facts, we use Corollary \ref{cor:unique} to conclude that $\tau=1$ indeed. 
\end{proof}
%

%%%%%%%%%%
\subsection{Treatment for the case of positive wavespeed}
We display a number of lemmas, whose purpose is to show that the case of an arbitrary $\sigma \in (0,\sigma^*)$
can be reduced to the specific situation studied in the previous subsection. First we show that fairly general initial data (in terms of support size) can be handled.
\begin{lemma}
\label{lm:4.3}
Let $u_0$ be as in the statement of Theorem \ref{th:main_bump} or \ref{th:main_front}, and $u(t)$ the corresponding entropy solution. Then there is a time instant $t^*$ such that we can find a configuration $w_0$ given by Corollary \ref{cor:2.4}, item \ref{lm:2.4_it2}, that lies below $u(t^*)$.
\end{lemma}
\begin{proof}
According to Definition \ref{def:espb}, the function $t \mapsto \lVert u(t) \rVert_{L^1(I)}$ is continuous for any bounded interval $I$ and $T_{a,b}(u(t)) \in \mathrm{BV}_{\mathrm{loc}}(\R)$ for a.e. $t>0$ and $0<a<b$. As a consequence, by taking $I$ such that $\lVert u_0 \rVert_{L^1(I)}>0$ (which exists since $u_0$ is nonzero) one finds $t_0 \geq 0$ such that $u(t_0)$ verifies the assumptions of Lemma \ref{lemma:separation_TBV}, and thus there exists an interval $I:=[f_{\mathrm{l}},f_{\mathrm{r}}]$ such that one has that $u(t_0,x) \geq \alpha_I$ for a.e. $x \in I$, for some $\alpha_I>0$. Using now the subsolutions constructed in \cite[Proposition 2]{Andreu2006}, see also \cite[Theorem 3.10]{Andreu2010FKPP}, we find that $u(t,x)\ge \alpha_I O(e^{-\alpha t -\beta t^2})$ for a.e. $x \in [f_l-ct,f_r+ct]$. 

 This lower bound is the value of $\alpha$ to be inserted in the support bound in Corollary \ref{cor:2.4}, item \ref{lm:2.4_it2}. Since $K$ is decreasing, there will be no loss of generality if we assume that such value is smaller than $1/2$. Then we choose $t^* \geq 0$ in order to have the length of $[f_l-ct^*,f_r+ct^*]$ to be not smaller than the support bound $|\mbox{supp}\, w_0|\le 2c/K(\alpha)$ for $\alpha=1/2$. The following choice does the job:
\[
t^*:=\left(\frac{1}{K(1/2)}-\frac{f_r-f_l}{2c}\right)^+\:.
\]
\end{proof}
Combining Lemma \ref{lm:4.3} with Proposition \ref{pr:fundamental_comparison} and the comparison principles (Theorems \ref{th:subsuper} and \ref{th:subsuper_bis}) we obtain the following: 
\begin{proposition}
\label{pr:case_zero}
 Let $0 \leq u_0\leq 1$ be nonzero. Let $u(t)$ be an entropy solution of \eqref{eq:modelo1}, having $u_0$ as initial datum, that is described in Theorems \ref{th:main_bump} or \ref{th:main_front} respectively.  
 Then, there holds that $\lim_{t\to \infty} u(t,x)=1$, uniformly over bounded spatial intervals.
\end{proposition}
%%%
Our next aim is to extend Proposition \ref{pr:case_zero} to the case of a comoving frame with speed $0 < \sigma < \sigma^*$. The following is a straightforward observation:
\begin{lemma}
\label{lm:sigmage0}
Let $\sigma_1,\sigma_2 \in [0,+\infty[$.
Let $v^{(\sigma_1)}$ and $v^{(\sigma_2)}$ be two solutions of \eqref{eq:comoving} associated to $\sigma=\sigma_1$ and $\sigma=\sigma_2$ respectively,  with the same  initial datum $0\le v_0\in (L^1 \cap L^\infty)(\R)$. Then we have that 
\[
v^{(\sigma_1)}(t,x-(\sigma_2-\sigma_1)t)=v^{(\sigma_2)}(t,x)\quad \text{for}\ t\ge 0.
\]
\end{lemma}
\begin{proof}
    Fix $(t,x) \in \R_0^+ \times \R$. According to Definition \ref{def:solution_movingframe}, we have that $v^{(\sigma_1)}(t,x-\sigma_1 t)=u(x,t)=v^{(\sigma_2)}(t,x-\sigma_2t)$, which after a change of variables proves the claim.
\end{proof}
\begin{lemma}
\label{lm:sub_profile}
Fix $\sigma \in ]0,\sigma^*[$. Let $w_\sigma$ be a static subsolution of \eqref{eq:comoving} with  spatial support given by a bounded interval and satisfying $\|w_\sigma\|_\infty<1$, as given by Corollary \ref{cor:nice_subsols}. Let $u_0$ be an initial datum as in Theorem \ref{th:main_bump} or \ref{th:main_front}, and $v^{(\sigma)}(t)$ the associated entropy solution for \eqref{eq:comoving}. Then, there is a time instant $t^*$ such that (possibly after a spatial translation) $v^{(\sigma)}(t^*)\ge w_\sigma$.
\end{lemma}
\begin{proof}
First we use Lemma \ref{lm:sigmage0} to reduce to the situation with $\sigma=0$, namely $v^{(0)}(t,x):=v^{(\sigma)}(t,x+\sigma t)$ defines a solution of \eqref{eq:comoving} for $\sigma=0$ with initial datum $v_0$. We can apply Proposition \ref{pr:case_zero} to this specific situation and extract consequences for $v^{(\sigma)}$. If we fix some $L>0$ and some $0<\alpha<1$, we can find some $\bar t>0$ such that $v^{(0)}(t,x)\ge \alpha$ for every $x\in [0,L]$ and every $t\ge \bar t$. Therefore, $v^{(\sigma)}(t,x)\ge \alpha$ for every $x\in [-\sigma t,L-\sigma t]$ and every $t\ge \bar t$. Now it suffices to choose $L$ larger than the length of the support of $w_\sigma$ and $\alpha$ such that $1\ge \alpha \ge \|w_\sigma\|_\infty$. Given this situation, we can find a spatial translation of $w_\sigma$ such that the statement holds.
\end{proof}
Lemma \ref{lm:sub_profile} in combination with the comparison principles (Theorems \ref{th:subsuper} and \ref{th:subsuper_bis}) readily implies Theorem \ref{th:lower_comparison} below, which provides the first part of the statements of Theorems \ref{th:main_bump} and \ref{th:main_front}.
\begin{theorem}
\label{th:lower_comparison}
Let $0 \leq u_0 \leq 1$ be as in the statement of Theorem \ref{th:main_bump} or Theorem \ref{th:main_front}. Let $0<\sigma<\sigma^*$ and consider $u$ the entropy solution of \eqref{eq:modelo1} with initial datum $u_0$ described in the aforementioned theorems. Then, $\lim_{t\to \infty} u(t,x+ \sigma t)=1$ uniformly on compact intervals. Moreover, if $u_0$ is compactly supported then one also has that $\lim_{t\to \infty} u(t,x- \sigma t)=1$ uniformly over bounded spatial intervals.
\end{theorem}
%%%%%%%%%%%%%%%%%

\section{On convergence to zero of solutions in fast comoving frames}\label{sect:sup}
The main result of this section, Theorem \ref{th:upper_comparison_extra}, is based on the following construction.

\begin{lemma}
\label{lm:neu_supersols}
Assume that $\sigma^*<c$ and let $\sigma \in ]\sigma^*,c[$. Then, there exists a supersolution $u$ of \eqref{eq:modelo1} with the following properties:
\begin{enumerate}

\item
\label{prop:1}
$u(t,x)=w(x-\sigma t)$ for some profile function $w:\R \rightarrow [0,1]$.

\item
\label{prop:2}
The profile $w$ is continuous over $\R$ and  constantly equal to one in $]-\infty,0]$. It is also strictly decreasing and regular on $]0,+\infty[$.

\item
\label{prop:3}
The profile $w$ decays to zero at $\xi=+\infty$ exponentially fast. More precisely, there exists some $\lambda_1 \in ]-\theta_{max},-\theta_{min}[$ such that 
\[
\lim_{\xi \to +\infty}e^{\lambda_1\xi}u(\xi) \in ]0,+\infty[\:,
\]
where $\theta_{min}:=-\frac{c}{\nu}\sqrt{2}$ and 
$\theta_{max}:=-\frac{K(0)}{\sigma}.$
\end{enumerate}
\end{lemma}
The proof of Lemma \ref{lm:neu_supersols} will require the use of the following result:
\begin{lemma}
\label{estimacion}
Let $\sigma^*<\sigma<c$ and let $\bar{r}\in ]0,1[$ be the smallest positive root of
\begin{equation}
\frac{r}{\sqrt{1-r^2}}
\left(\frac{c}{\nu}
r - \frac{\sigma}{\nu} \right) + \frac{K(0)}{c }=0. \label{eq:aqui}
\end{equation}
Then, $\bar r < \sqrt{\frac{2}3}.$ Moreover,   
\begin{equation}
\label{eq:lambda2}
    \frac{\sigma}{c}-2\bar{r}+\bar{r}^3>0
\end{equation}
\end{lemma}
\begin{proof}
It follows from the results of \cite{Campos2013} that, given $\sigma \in ]\sigma^*,c[$, equation \eqref{eq:aqui} has two distinct roots, $0<\bar r<\bar{\bar{r}}<1$. Now let $h(r)$ denote the rhs. of \eqref{eq:aqui} as a function of $r\in [0,1[$. We readily check that $h(0)=K(0)/c>0$ and $\lim_{r\to 1^-} h(r)=+\infty$. Therefore, $h'(\bar r)<0$ and \eqref{eq:lambda2} follows.

It only remains to show that $\bar r\leq \sqrt{\frac{2}3}.$
 The critical point $\tilde r \in ]\bar r, \bar{\bar{r}}[$ such that $h'(\tilde r)=0$ satisfies
$$
c \tilde r (\tilde r^2-2)+\sigma=0.
$$
In fact, $\tilde r<\hat{r}:=\sqrt{\frac{2}{3}}$. Indeed, the function $g(r)= c r ( r^2-2)+\sigma$  is positive at $r=0$ and negative for $r=1$. Moreover, $g$ has a zero in $]-\infty,0[$ and another one in $]1,\infty [$, so that $\tilde r$ is the only zero of $g$ in $]0,1[$. On the other hand, one readily checks that $g$ has exactly one critical point in $]0,1[$, which is $\hat{r}$, and that such a point is the only global minimum of $g$ on $[0,1]$ (indeed, $g$ is strictly convex in $]0,1[$), so that $g(\hat r)<g(\tilde{r})=0$. By recalling that $g$ is positive at zero, it follows that $\tilde r$ belongs to $]0,\hat  r[$, and therefore $\bar r < \tilde{r} < \hat{r}=\sqrt{\frac{2}{3}}$ as we wanted to show.
\end{proof}
\begin{proof}[Proof of Lemma \ref{lm:neu_supersols}]
{\em Step 1: profile construction.} The nonconstant part of the profile $w$ is constructed using an orbit of \eqref{eq:ecuaciondif}.  When $\sigma^*<c$ and we pick $\sigma>\sigma^*$, the analysis in \cite{Campos2013} shows that the planar diagram \eqref{eq:ecuaciondif} has at least two equilibrium points on the segment $\{u=0\}\times \{r\in ]0,1[\}$. Let $\bar r$ be the vertical coordinate of the lowest such equilibria. Given that $K$ is decreasing, the flux of \eqref{eq:ecuaciondif} along the segment $\{r=\bar r\}$ points downwards. Then, an analysis similar to that performed in \cite{Campos2013} ensures that, for each $\tilde r \in ]0,\bar r[$, there exists a maximal orbit of \eqref{eq:ecuaciondif}, $(U(\xi),R(\xi))$, with the following properties: (i) it is defined over a half-line -without any loss of generality, we take this half-line to be $[0,+\infty[$, (ii) $\lim_{\eta \to 0^+} (U,R)=(1,\tilde r)$ and (iii) $\lim_{\eta \to +\infty} (U,R)=(0,\bar r)$. Then we define
\[
w(\xi):=\left\{
\begin{array}{lr}
1 & \xi \in ]-\infty,0]
\\
U(\xi) & \xi \in ]0,+\infty[
\end{array}
\right.
\:.
\]
This construction ensures that properties {\em \ref{prop:1}} and {\em \ref{prop:2}} are automatically verified.

{\em Step 2: the supersolution inequality.} This is very similar to the proof of Lemma \ref{lm:st_sbsl}; therefore, we only point out the main differences.  We work with the original equation, hence we are to prove that \eqref{eq:entropy_supersol} holds true for our supersolution ansatz $u(t,x)=w(x-\sigma t)$. Note that $u(t)$ is supported on the full line. Also, it is regular at the interior, except for the corner at $x=\sigma t$ that arises from the matching of the constant state $u=1$ with the orbit $U(\xi)$. Let us track this by defining $\eta(t):=\sigma t$. 

In what follows we consider $\phi \in \mathcal{D}(Q_T)^+$ and truncations $T \in \mathcal{T}^+,\ S \in \mathcal{T}^-$. There are no singular terms in \eqref{eq:entropy_supersol} arising from jump discontinuities of $u$. Therefore, the proof reduces to check the following inequality:
\begin{equation}
\label{eq:ac_part_supersol}
 u_t \ge \a(u,u_x)_x + F(u)\:.
 \end{equation}
This is to hold in the sense of distributions for $t\in ]0,T[$ and $x\in \R$. However, note that, by construction, \eqref{eq:ac_part_supersol} holds automatically in the classical sense in $]-\infty,\eta(t)[$ and in $]\eta(t),+\infty[$ separately, for each $t\in ]0,T[$. Note also that $\a(u,u_x)_x$ has a singular part given by the measure  
\[
\left( {\bf z}(\eta^+) - {\bf z}(\eta^-)\right) \delta_{x=\eta(t)}\:.
\]
where ${\bf z}(\eta^+)$ and ${\bf z}(\eta^-)$ are the lateral traces of the flux ${\bf a}(u,u_x)$ at $x=\eta(t)$.
Clearly ${\bf z}(\eta^-)=0$ and ${\bf z}(\eta^+)<0$. Therefore, the only singular term in \eqref{eq:ac_part_supersol} has a negative weight and thus the inequality \eqref{eq:ac_part_supersol}, when restricted to the singular parts, is trivially verified. This entails that \eqref{eq:ac_part_supersol} is verified in the distributional sense, as required.

 {\em Step 3: description of the exponential tails.}  Recall that $\sigma^*<\sigma<c$ in what follows. The Jacobian matrix of the planar diagram at an arbitrary point $(u,r)$ reads
\[
J[u,r]=
\left(
\begin{array}{cc}
-\frac{c}{\nu} \frac{r}{\sqrt{1-r^2}} & -\frac{c}{\nu} \frac{u}{(1-r^2)^{3/2}}
\\ \\
\frac{K'(u)}{c} & -\frac{c}{\nu} \frac{\frac{\sigma}{c} -2 r +r^3}{(1-r^2)^{3/2}}
\end{array}
\right)\:.
\]
When evaluated at points of the form $(0,\bar r)$ we get
\[
J[0,\bar r]=
\left(
\begin{array}{cc}
-\frac{c}{\nu} \frac{\bar r}{\sqrt{1-\bar r^2}} & 0
\\ \\
\frac{K'(0)}{c} & -\frac{c}{\nu} \frac{\frac{\sigma}{c} -2 \bar r +\bar r^3}{(1-\bar r^2)^{3/2}}
\end{array}
\right)\:.
\]
This has the structure
\[
\left(
\begin{array}{cc}
-\lambda_1 & 0
\\ \\
X & -\lambda_2
\end{array}
\right)\:;
\]
where $\lambda_1>0$. The eigenvalues of such a matrix will be referred as  $-\lambda_1$ and $-\lambda_2$;  the value of $X$ is not relevant for what follows. Using \eqref{eq:lambda2} in Lemma \ref{estimacion} it follows that $\lambda_2>0$. From \eqref{eq:aqui} in Lemma \ref{estimacion}, we obtain
\begin{equation}\label{eq:identity_lambda1}
    \lambda_1 \left( \frac{\sigma}{c}-\bar r\right) =\frac{K(0)}{c}.
\end{equation}
Using \eqref{eq:identity_lambda1} one gets, since $\bar r>0$
\begin{equation}\label{eq:lambda_lower}
    \lambda_1 > \frac{K(0)}{\sigma}.
\end{equation}
Moreover, one observes that by definition of $\lambda_1$
\begin{equation}\label{eq:lambda_upper}
    \lambda_1 < \frac{c}{\nu}\sqrt{2}
\end{equation}
as $\overline{r}<\sqrt{\frac{2}{3}}$. To sum up, from \eqref{eq:lambda_lower} and \eqref{eq:lambda_upper}
\begin{equation}\label{eq:lambda_ineq_final}
    -\theta_{max}< \lambda_1 < -\theta_{min}.
\end{equation}
Moreover, the structure of $J[0,\bar r]$ implies that $(0,\bar r)$ is a hyperbolic rest point of \eqref{eq:ecuaciondif}. Therefore, one can linearize \eqref{eq:ecuaciondif} near the equilibrium $(0,\bar r)$ to obtain that
\begin{equation}\label{eq:Linearization}
    \mbox{For all } \delta \in [0,\min\{ \lambda_1,\lambda_2 \} ), \mbox{ one has } \sup_{\xi \in \R}e^{\delta \xi}\left(\lvert u(\xi) \rvert +\lvert r(\xi)-\bar r \rvert\right) <+\infty.
\end{equation}
At this point, the result follows from \eqref{eq:lambda_ineq_final} and the claim below.

{\em Step 4: an auxiliary result.}
 We claim that  there exists a constant $C>0$ such that 
 \[
 \lim_{\xi\to +\infty} e^{\lambda_1\xi}u(\xi)=C,
 \]
 which finishes the proof. To prove this, we notice first that, using \eqref{eq:ecuaciondif}, we readily get that
\[
\lim_{\xi\to \infty}\frac{u'(\xi)}{u(\xi)}=\displaystyle - \frac{c}{\nu} \frac{\overline{r}}
 {\sqrt{1-\overline{r}^2}}=-\lambda_1.
\]
Note that $r\mapsto \frac{r}
 {\sqrt{1-r^2}}$ is Lipschitz continuous in a neighborhood of $\bar r$. Having this in mind, as well as \eqref{eq:Linearization}, we notice that $\xi \mapsto \frac{u'(\xi)}{u(\xi)}+\lambda_1$ is integrable in a neighborhood of $+\infty$, say $]\xi_0,+\infty[$ for some $\xi_0>0$. Therefore, we get to
 $$
 \ln u(\xi)+\lambda_1 \xi=\int _{\xi_0}^\xi \left (\frac{u'(\xi)}{u(\xi)}+\lambda_1\right ) d \xi+\ln u(\xi_0)+\lambda_1 \xi_0.
 $$
 Now we take the exponential of both sides of this identity and the claim follows. 
\end{proof}

\begin{remark}
The existence of the former supersolutions when $\sigma^*<c$ already shows that, even though supports spread at the rate given by $c$, solutions cannot be too large at the leading front. 
\end{remark}
We can now show the following:
\begin{theorem}
\label{th:upper_comparison_extra}
Let $u_0$ be as in the statement of Theorem \ref{th:main_bump} or Theorem \ref{th:main_front}. Let $\sigma >\sigma^*$. Then, $\lim_{t\to \infty} u(t,x+ \sigma t)=0$ uniformly over bounded spatial intervals -in a similar way with $\lim_{t\to \infty} u(t,x- \sigma t)=0$
if $u_0$ is compactly supported.
\end{theorem}
\begin{proof}
Assume first that $\sigma^*=c$. The result then follows by comparing with the Heaviside function as a super-solution, either through Theorem \ref{th:subsuper} or Theorem \ref{th:subsuper_bis}.

Assume now that $\sigma^*<c$. Being $\sigma>\sigma^*$ fixed, let $\sigma_1 \in ]\sigma^*,\min\{\sigma,c\}[$ be arbitrary if $u_0$ is as in Theorem \ref{th:main_bump} or as in the statement of Theorem \ref{th:main_front} otherwise. Let us denote by $u^{(\sigma_1)}$ the supersolution constructed in Lemma \ref{lm:neu_supersols}. We claim that $u_0(x)\le u^{(\sigma_1)}(t=0,x)$ for a.e. $x \in \R$. This is clear if $u_0$ is as in Theorem \ref{th:main_bump}, as then $u_0(x)=0$ for all $x$ large enough. If $u_0$ is as in Theorem \ref{th:main_front}, the claim follows from property \ref{prop:3} in Lemma \ref{lm:neu_supersols} in combination with assumption \eqref{eq:decay_initialdatum} on $u_0$. Therefore, using Theorem \ref{th:subsuper_bis} we get that $u(t,x)\le u^{(\sigma_1)}(t,x)$ for each fixed $t>0$ and for a.e. $x\in \R$. Now fix $\epsilon \ll 1$. Then there is some $L=L(\epsilon)>0$ such that $u^{(\sigma_1)}(t=0,x)\le \epsilon$ for $x\ge L$. In this way, we get that $u(t,x)\le \epsilon$ for $x\ge L+t \sigma_1$. Since $\sigma > \sigma_1$, the statement for $u(t,x+ \sigma t)$ follows. In the compactly supported case, we may just reverse the spatial orientation to get the complementary statement.
\end{proof}

%

%

%%%%%
%%%%%%%%%%%
\bibliographystyle{abbrv}
\bibliography{ourbib}
\end{document}